\documentclass[a4paper,11pt]{article}
\usepackage[margin=25mm]{geometry}
\usepackage[no-math]{fontspec}
\newfontface\captioncirclefont{HaranoAjiMincho-Regular.otf}
\usepackage{amsmath,amssymb,amsthm}
\numberwithin{equation}{section}
\newtheorem{theorem}{Theorem}[section]
\newtheorem{proposition}[theorem]{Proposition}
\newtheorem{lemma}[theorem]{Lemma}
\newtheorem{corollary}[theorem]{Corollary}
\newtheorem{maintheorem}{Theorem}

\theoremstyle{definition}
\newtheorem{definition}[theorem]{Definition}
\newtheorem{example}[theorem]{Example}
\newtheorem{remark}[theorem]{Remark}

\usepackage{enumitem}
\setlist[enumerate]{label=\textup{(\arabic*)}}
\usepackage{array,booktabs,tikz}
\usetikzlibrary{arrows.meta,positioning,calc}
\usepackage{xcolor}
\definecolor{figureInk}{HTML}{232438}
\definecolor{figureEdge}{HTML}{3A3C58}
\definecolor{figureAccent}{HTML}{565EA8}
\definecolor{figureGrid}{HTML}{CDD2EC}
\definecolor{figureFrost}{HTML}{EEF0FA}
\definecolor{figureRose}{HTML}{A24F6C}
\definecolor{figureBlush}{HTML}{FBEFF3}
\tikzset{
  paper diagram/.style={x=1cm,y=1cm,font=\small,text=black},
  paper line/.style={draw=figureEdge,line width=.6pt},
  paper arrow/.style={paper line,-{Stealth[length=2mm]}},
  paper label/.style={font=\footnotesize,inner sep=2pt},
  paper box/.style={draw=figureEdge,line width=.5pt,fill=white,rounded corners=2pt,
    align=center,inner xsep=6pt,inner ysep=4pt},
  paper decision/.style={paper box,fill=figureFrost},
  paper result/.style={paper box,draw=figureRose,fill=figureBlush},
  fan diagram/.style={paper diagram,
    fgrid/.style={thin,figureGrid},
    faxis/.style={very thin,figureGrid},
    ray/.style={line width=.8pt,figureAccent},
    cray/.style={line width=.6pt,dash pattern=on 2.4pt off 1.8pt,figureInk},
    orig/.style={thin,figureInk},
    bdia/.style={rectangle,rotate=45,draw=figureAccent,fill=white,line width=.55pt,
      minimum size=3.9pt,inner sep=0pt},
    bead/.style={circle,draw=figureEdge,fill=white,line width=.5pt,
      minimum size=3.0mm,inner sep=0pt,font=\scriptsize},
    beadact/.style={bead,draw=figureRose,fill=figureBlush,line width=.75pt,text=black},
    tarr/.style={paper arrow}}
}
\usepackage{caption}
\usepackage[section]{placeins}

\DeclareCaptionFont{paperfigure}{\small\color{black}}
\usepackage[hyperfootnotes=false]{hyperref}
\hypersetup{unicode=true,colorlinks=true,linkcolor=blue!50!black,citecolor=green!35!black,
 urlcolor=blue!60!black,pdftitle={Cluster realization of q-Painlevé symmetries revisited},pdfauthor={Yuma Mizuno}}
\usepackage[backend=biber,style=numeric-comp,maxbibnames=99,giveninits=true,isbn=false]{biblatex}

\DeclareFieldFormat*{title}{\mkbibemph{#1}}
\DeclareFieldFormat{journaltitle}{#1}
\DeclareFieldFormat{booktitle}{#1}
\renewbibmacro{in:}{\ifentrytype{article}{}{\printtext{\bibstring{in}\intitlepunct}}}
\usepackage{titling}
\predate{}\postdate{}\date{}
\makeatletter
\newcommand{\titlenote}[1]{\begingroup\renewcommand{\thefootnote}{}%
 \renewcommand{\@makefntext}[1]{\parindent=1em ##1}\footnotetext{#1}\endgroup}
\makeatother

\newcommand{\Z}{\mathbb{Z}}
\newcommand{\Q}{\mathbb{Q}}
\newcommand{\R}{\mathbb{R}}
\newcommand{\C}{\mathbb{C}}
\newcommand{\N}{\mathbb{N}}
\newcommand{\PP}{\mathbb{P}}
\newcommand{\FF}{\mathbb{F}}
\DeclareMathOperator{\Pic}{Pic}
\DeclareMathOperator{\Hom}{Hom}
\DeclareMathOperator{\Isom}{Isom}
\DeclareMathOperator{\Aut}{Aut}
\DeclareMathOperator{\Spec}{Spec}
\DeclareMathOperator{\Nef}{Nef}
\DeclareMathOperator{\rk}{rk}
\DeclareMathOperator{\im}{im}
\DeclareMathOperator{\Adm}{Adm}
\newcommand{\op}{\mathrm{op}}
\title{Cluster realization of $q$-Painlevé symmetries revisited}
\author{Yuma Mizuno}
\begin{document}
\maketitle
\begin{abstract}
We show that the cluster modular groupoid of $q$-Painlevé type is contravariantly equivalent to the groupoid whose objects are Picard lattices with boundary and whose morphisms are isometries with a boundary correspondence that preserve the boundary orientation.
We give a combinatorial algorithm based on Sarkisov factorization for finding the cluster transformation corresponding to a given lattice isometry.
\end{abstract}

\section{Introduction}
The $q$-Painlevé equations were introduced and studied as multiplicative discrete ($q$-difference) versions of the Painlevé equations, through the method of singularity confinement and the monodromy-preserving deformation of linear $q$-difference equations \cite{rgh,js}.
Sakai \cite{sakai} formulated the $q$-Painlevé equations on families of rational surfaces with anticanonical cycles.
The orthogonal complement of the sublattice spanned by the classes of the boundary components is an affine root lattice in the Picard lattice.
Isometries of the Picard lattice that preserve the canonical class and the monoid of effective divisor classes (Cremona isometries) induce birational transformations on the family of surfaces.
Translations in the Weyl group of this affine root lattice give the time evolutions of the $q$-Painlevé equations.
There has also been work on realizing the $q$-Painlevé equations by cluster mutations \cite{okubo,bgm,mizuno}.
A rational surface with its anticanonical cycle as boundary forms a log Calabi--Yau pair (Looijenga pair), which admits a toric model (a blowup of points on boundary components of a toric surface) after blowing up nodes of the boundary as needed \cite[Lemma~1.3]{ghkmod}.
By the construction of Gross--Hacking--Keel \cite[Lemma~3.2]{ghkbir}, elementary transformations between toric models correspond to cluster mutations on Fock--Goncharov cluster Poisson varieties \cite{fg}.
Interpreting Sakai's families of surfaces as toric models via this correspondence factors the action of isometries, including time evolution, into sequences of cluster mutations \cite{mizuno}.

In this paper we refine this correspondence and determine the relationship between cluster transformations of $q$-Painlevé type and isometries of Picard lattices as an equivalence of groupoids.
Throughout, the base field is the field of complex numbers $\C$.
We call the combinatorial data of a toric model a \emph{toric presentation} (Section~\ref{sec:setup}).
Consider a toric presentation $S$ of a rational surface with a nef anticanonical cycle of self-intersection $0$ (square-zero), and let $\Pic(Y_S)$ be the Picard lattice of the corresponding surface, $D_S$ its boundary with cyclic order and orientation, and $\varepsilon_S$ its exchange matrix (Sections~\ref{sec:setup} and \ref{sec:iso}).
We call the groupoid with these labeled exchange matrices as objects and the birational maps between seed tori induced by mutations and label permutations as morphisms the \emph{cluster modular groupoid} $\mathcal{C}$,
and the automorphism group $\Gamma_{\varepsilon_S}=\Aut_{\mathcal{C}}(\varepsilon_S)$ of each object the \emph{cluster modular group} \cite[Def.~2.8]{mizuno} (cf.\ \cite[§1.2.5]{fg}),
writing $\widehat{\mathcal{C}}$ and $\widehat{\Gamma}_{\varepsilon_S}$ for their respective extensions that also include the inversion taking every variable to its reciprocal.
We call an isometry of Picard lattices matching the boundary components with a specified orientation sign and cyclic shift an \emph{isometry with a boundary correspondence}, and write $\Isom_\partial$ and $\mathrm{O}(\Pic(Y_S),D_S)$ for the morphism sets and automorphism groups of those preserving the boundary orientation.
We write $\widehat{\Isom}_\partial$ and $\widehat{\mathrm{O}}(\Pic(Y_S),D_S)$ for the morphism sets and automorphism groups when reversal of the boundary orientation is also allowed (Section~\ref{sec:null}).
\begin{maintheorem}[Cluster modular groupoids and groups of $q$-Painlevé type]\label{main:qgroupoid}
The cluster modular groupoid $\mathcal{C}$ is contravariantly equivalent to the groupoid whose objects are pairs $(\Pic(Y_S),D_S)$ and whose morphisms are isometries with a boundary correspondence that preserve the boundary orientation.
The extension $\widehat{\mathcal{C}}$ is contravariantly equivalent to the groupoid whose objects are these pairs and whose morphisms are isometries with a boundary correspondence.
In particular, for any two such toric presentations $S,T$ we have bijections and group isomorphisms
\begin{align*}
 \Hom_{\mathcal{C}}(\varepsilon_S,\varepsilon_T)&\simeq\Isom_\partial(\Pic(Y_T),\Pic(Y_S)),
 & (\Gamma_{\varepsilon_S})^\op&\simeq\mathrm{O}(\Pic(Y_S),D_S),\\
 \Hom_{\widehat{\mathcal{C}}}(\varepsilon_S,\varepsilon_T)&\simeq\widehat{\Isom}_\partial(\Pic(Y_T),\Pic(Y_S)),
  & (\widehat{\Gamma}_{\varepsilon_S})^\op&\simeq\widehat{\mathrm{O}}(\Pic(Y_S),D_S).
\end{align*}
\end{maintheorem}

Theorem~\ref{main:qgroupoid} is proved in Section~\ref{sec:fulltorus}.
Surjectivity in this theorem is based on the following result, which factors isometries with a boundary correspondence, including that correspondence, into sequences of elementary operations such as mutations.
This factorization also holds for general toric presentations with anticanonical cycles of arbitrary self-intersection, including the square-zero case.
For general toric presentations $S,T$, we call an isometry with a boundary correspondence \emph{admissible} if it preserves the component of the positive cone containing ample classes and the set of positive numerical exceptional classes, and we refer to cluster mutations, fan subdivisions and $\mathrm{SL}_2(\Z)$ transformations, label permutations, changes of boundary starting point, and reversals of orientation, among others, as \emph{elementary operations} (Section~\ref{sec:setup}).
\begin{maintheorem}\label{main:alg}
There is a combinatorial algorithm whose input consists of any two toric presentations $S,T$ and an admissible isometry $g:\Pic(Y_T)\to\Pic(Y_S)$ equipped with a boundary correspondence given by an orientation sign $\eta\in\{\pm1\}$ and a cyclic shift $h$,
and whose output is a finite sequence of elementary operations from $S$ to $T$.
The isometry $\Pic(Y_T)\to\Pic(Y_S)$ induced by this sequence agrees with $g$, and the boundary correspondence agrees with $(\eta,h)$.
In particular, if $\eta=1$ so that the boundary orientation is preserved, the output sequence contains no reversal of orientation.
\end{maintheorem}

We prove Theorem~\ref{main:alg} in Section~\ref{sec:algorithm}. In Section~\ref{sec:algorithm-termination} we prove that the procedure terminates and check that the resulting sequence of operations realizes the input lattice action and boundary correspondence.
In Section~\ref{sec:iso} we prove injectivity by comparing blowups with varying centers and, together with Theorem~\ref{main:alg}, obtain a contravariant equivalence for fixed toric presentations (Theorem~\ref{thm:iso}).
In Section~\ref{sec:fulltorus} we show that the functor extracting the exchange matrix from a toric presentation is an equivalence of categories in the square-zero case. Using this and the admissibility in Corollary~\ref{cor:auto}, we deduce Theorem~\ref{main:qgroupoid}.

Finally, we discuss the relationship with the existing literature.
The cluster realizations of Okubo \cite{okubo} and Bershtein--Gavrylenko--Marshakov \cite{bgm} proceed case by case for each equation and each quiver,
and the proof of Mizuno \cite{mizuno} using toric models also relied on the classification of $T$-polygons into $10$ types \cite[Thm.~6]{knp} and on constructions for each representative based on \cite{bgm} \cite[Thms.~3.32, 3.35]{mizuno}.
In contrast, Theorem~\ref{main:alg} constructs a mutation sequence directly from any admissible isometry without using the classification into types,
and Theorem~\ref{main:qgroupoid} proves the equality between the extended cluster modular group including inversion and the symmetry group (Sakai's group of Cremona isometries for a generic surface), as conjectured by Bershtein--Gavrylenko--Marshakov immediately after Theorem 3.1 for the $8$ types with at least $3$ boundary components \cite[Thm.~3.1]{bgm}.
For types $E_8^{(1)},E_7^{(1)}$ (with $1,2$ boundary components), the cluster modular group $\Gamma_{\varepsilon_S}$ agrees with the group of Cremona isometries, and the extension $\widehat{\Gamma}_{\varepsilon_S}$ has an additional direct factor $\{\pm1\}$ of order $2$ that reverses the orientation of the boundary (Remark~\ref{rem:cremona}).

The proof of Theorem~\ref{main:alg} (Section~\ref{sec:algorithm}) uses the degree and case distinctions of Lutz's Sarkisov factorization for birational maps of log Calabi--Yau surfaces \cite[Appendix, Thm.~A.4, Def.~A.10, Prop.~A.11]{lutz} and works entirely with the combinatorics of the fan and Picard lattice by computing the multiplicity at each center from the given admissible isometry and choosing the fiber to track (Remark~\ref{rem:lutz}).
Although combining Lutz's geometric factorization with the Torelli theorem of Gross--Hacking--Keel \cite{ghkmod} gives another proof of Theorem~\ref{main:alg} (Appendix~\ref{app:geom}),
we can conversely deduce a Torelli-type theorem (existence of an isomorphism of surface pairs) from Theorem~\ref{main:alg} because the combinatorial proof in Section~\ref{sec:algorithm} uses no Torelli theorem (Remark~\ref{rem:converse-torelli}).

Relatedly, Mandel \cite{mandel} studies the classification of rank-$2$ cluster varieties and the action of the cluster modular group on the tropicalization in the positive case. Lutz also gives a geometric proof of the classification of $T$-polygons up to mutation equivalence \cite[Thm.~4.16]{lutzpolygons}, and Bousseau shows that for seeds in a rank-$2$ lattice one can restrict linear isomorphisms to $\mathrm{SL}_2(\Z)$ \cite[Thm.~2.18]{bousseau}.

\paragraph*{Acknowledgments.}
The author was supported by the Irish Research Council Advanced Laureate Award IRCLA/\allowbreak 2023/\allowbreak 1934 held by Robert Osburn.

\paragraph*{Use of AI.}
The author used LLMs for research, manuscript preparation, and formalization in Lean.

\section{Toric presentations and Picard lattices}\label{sec:setup}
\subsection{Toric presentations}
Let $N$ be a free abelian group of rank $2$, and fix a primitive volume form $\det:N\times N\to\Z$.
Represent a smooth complete fan $\Sigma$ in $N$ by distinct primitive ray vectors
$u_0,\ldots,u_{s-1}\in N$ going around once counterclockwise. We read the indices modulo $s$ and have $\det(u_j,u_{j+1})=1$ for each $j\in\Z/s\Z$.
We identify the set of $1$-dimensional cones of $\Sigma$ with the set $\Sigma(1)=\{u_0,\ldots,u_{s-1}\}\subset N$ of their primitive generators.

Write $\overline{Y}_\Sigma$ for the smooth complete toric surface defined by the fan $\Sigma$. Each ray $u\in\Sigma(1)$ corresponds to a toric boundary component of $\overline{Y}_\Sigma$.
Index the $r$ blowups at smooth points of the toric boundary away from its nodes (hereafter called \emph{interior points}) by $i\in I=\{1,\ldots,r\}$, calling $I$ the \emph{label set} and each $i\in I$ a \emph{label}.
Let $v_i\in\Sigma(1)$ be the ray of the boundary component containing the center of the blowup (when several points on the same boundary component are blown up, distinct labels $i\ne i'$ have $v_i=v_{i'}$).
For the standard basis $(e_i)_{i\in I}$ of $\Z^I$, write $v:\Z^I\to N$ for the group homomorphism sending each $e_i$ to $v_i$,
and assume that the family $(v_i)_{i\in I}$ spans $N\otimes\Q$.

For each label $i\in I$, choose an interior point on the toric boundary component corresponding to $v_i\in\Sigma(1)$, with all chosen points distinct (write $c$ for this configuration of points),
and let $\widetilde{Y}_c$ be the smooth projective rational surface obtained by blowing up these $r$ points.
Set $M=\Hom(N,\Z)$. Writing $d_u$ for the total transform of the toric boundary component corresponding to each ray $u\in\Sigma(1)$
and $E_i$ for the exceptional class of the blowup at the interior point with label $i\in I$,
we have the following presentation of the Picard lattice $\Pic(\widetilde{Y}_c)$ of $\widetilde{Y}_c$ by the presentation of divisor classes on a smooth complete toric surface \cite[§§4.1, 10.4]{cls},
\[
 \Pic(\widetilde{Y}_c)=
 \left(\bigoplus_{u\in\Sigma(1)}\Z d_u\right)
 \Big/\left\langle\sum_{u\in\Sigma(1)} m(u)d_u\ \middle|\ m\in M\right\rangle
  \ \oplus\ \bigoplus_{i\in I}\Z E_i.
\]
The intersection form on $\Pic(\widetilde{Y}_c)$ is determined as follows.
For each $j\in\Z/s\Z$, we have $d_{u_j}^2=-\det(u_{j-1},u_{j+1})$, and
for two distinct rays $u,u'\in\Sigma(1)$ we have $d_u\cdot d_{u'}=1$ if they are adjacent in $\Sigma$,
and $d_u\cdot d_{u'}=0$ otherwise.
Moreover, for every $i,i'\in I$ and $u\in\Sigma(1)$ we have $E_i\cdot E_{i'}=-\delta_{ii'}$ and $d_u\cdot E_i=0$.
This presentation and intersection form are independent of the choice of configuration $c$ of distinct interior points,
and any two configurations $c,c'$ give a unique isometry $\Pic(\widetilde{Y}_c)\xrightarrow{\sim}\Pic(\widetilde{Y}_{c'})$ matching each $d_u$ and each $E_i$.
We therefore suppress $c$ and write this Picard lattice simply as $\Pic(\widetilde{Y})$.
For each ray $u\in\Sigma(1)$, call the class obtained by subtracting the exceptional classes with labels $i\in I$ satisfying $v_i=u$ the \emph{strict transform} of the boundary component corresponding to $u$,
\[
 B_u=d_u-\sum_{i\in I,\,v_i=u}E_i.
\]

Given a lattice $L'$ with a symmetric bilinear form and an element $C\in L'$ with $C^2=-1$,
define the orthogonal projection $p_C:L'\to C^\perp$ by
\begin{equation}\label{eq:projection}
 p_C(x)=x+(x\cdot C)C\qquad(x\in L').
\end{equation}
Given a lattice $L'$ and a cyclic list $(C_0,\ldots,C_{m-1})$ ($m\geq2$) of its elements,
the \emph{contraction} of an entry $C_k$ with $C_k^2=-1$ replaces the lattice by $C_k^\perp\subset L'$
and applies $p_{C_k}$ to the entries other than $C_k$ to obtain the new cyclic list $(p_{C_k}(C_j))_{j\ne k}$.
Starting with $\Pic(\widetilde{Y})$ and the cyclic list $(B_{u_0},\ldots,B_{u_{s-1}})$ of strict transforms of the boundary,
repeat this contraction.
\begin{definition}\label{def:presentation}
A \emph{toric presentation} $S$ specifies the fan $\Sigma$ and the assignment $(v_i)_{i\in I}$ of rays to labels as above, together with
the order in which the boundary components are contracted and
the starting point of the remaining cyclic list.
The component contracted at each step must have square $-1$ in the lattice at that step, and at least $1$ component must remain.
\end{definition}
When we include the toric presentation $S$ in the notation, we write $\widetilde{Y}_{S,c}$ and $\Pic(\widetilde{Y}_S)$ for the surface and Picard lattice before contraction.
For a configuration $c$ of distinct interior points, write
$(Y_{S,c},D_{S,c})$ for the pair consisting of the smooth projective rational surface obtained by contracting the boundary components of $\widetilde{Y}_{S,c}$ in the specified order and the remaining boundary, and let $n$ be the number of remaining components.
The boundary $D_{S,c}$ has a \emph{boundary orientation} inherited from the counterclockwise order of the fan (the orientation of the directed cycle of $n$ components and the $n$ nodes joining them).
The Picard lattice $\Pic(Y_{S,c})$ after contraction also has canonical isometries under changes of the configuration $c$, so we write it simply as $\Pic(Y_S)$,
and denote the composition of the projections at each step by $p_S:\Pic(\widetilde{Y}_S)\to\Pic(Y_S)$.
Write $D_j$ ($j\in\Z/n\Z$, or $D_j^S$ as needed) for the classes of the boundary components listed from the starting point and $D_S$ for the boundary with its cyclic list and orientation,
and set the boundary sum to $\delta_S=\sum_{j\in\Z/n\Z}D_j$ and the canonical class to $K_S=-\delta_S$.
The pullback $\pi_S^*:\Pic(Y_S)\hookrightarrow\Pic(\widetilde{Y}_S)$ of the contraction morphism $\pi_S:\widetilde{Y}_{S,c}\to Y_{S,c}$ is a right inverse of $p_S$ and is the inclusion of the direct summand orthogonal to the classes of the contracted boundary components.

The lattice $\Pic(Y_S)$ is unimodular and has signature $(1,\rho-1)$, where $\rho=\rk\Pic(Y_S)$.
Indeed, for the fan of $\PP^2$ the rank is $1$ and the canonical class has square $9$. Subdivision by inserting the sum between two adjacent rays (star subdivision in Section 2.3) adds an orthogonal summand of square $-1$ and decreases the square of the canonical class by $1$.
Comparison with the fan of $\PP^2$ via a common subdivision gives rank $s-2$ and square $12-s$ for the canonical class of a fan with $s$ rays.
Each blowup at an interior point also adds one orthogonal summand of square $-1$.
Each contraction of a boundary component removes $1$ such summand. Hence
\begin{equation}\label{eq:rank}
 \rho=n+r-2,\qquad K_S^2+\rho=10.
\end{equation}
The classes $D_j$ ($j\in\Z/n\Z$) of the boundary components are linearly independent over $\Z$. Indeed, a relation among the strict transforms before contraction,
by $\sum_{u\in\Sigma(1)} m(u)B_u=-\sum_{i\in I} m(v_i)E_i$, comes from an element $m\in M$ with $m(v_i)=0$ for every $i\in I$,
and hence $m=0$ because $(v_i)_{i\in I}$ spans $N\otimes\Q$.
The kernel of the contraction is the sublattice spanned by the classes of the contracted boundary components, so no relation arises among the remaining classes after contraction.

\subsection{Admissible isometries}
Let $A_S\subset\Pic(Y_S)$ be the finite set consisting of the classes $D_j$ ($j\in\Z/n\Z$) of the boundary components and the projected exceptional classes $p_S(E_i)$ ($i\in I$).
Define the following set of lattice points and additive monoid using $A_S$.
\begin{equation}\label{eq:monoid}
 A_S^\vee=\{x\in\Pic(Y_S)\mid x\cdot a\geq0\ (a\in A_S)\},\qquad
 \mathcal{M}_S=A_S^\vee+\sum_{a\in A_S}\N a .
\end{equation}
Since $\Pic(Y_S)$ has signature $(1,\rho-1)$, the positive cone $\{x\in\Pic(Y_S)\otimes\R\mid x^2>0\}$ in $\Pic(Y_S)\otimes\R$ has two connected components.
Call a class $e\in\Pic(Y_S)$ with $e^2=K_S\cdot e=-1$ a \emph{numerical exceptional class}, and call it \emph{positive} if it belongs to $\mathcal{M}_S$.
Using the monoid $\mathcal{M}_S$, define the set $\mathcal{P}_S$ of lattice points in one connected component of the positive cone and the set $\mathcal{E}_S$ of positive numerical exceptional classes as follows.
\begin{align}
 \mathcal{P}_S&=\{x\in\Pic(Y_S)\mid x^2>0,\ 
   \exists y\in\mathcal{M}_S,\ y^2>0,\ x\cdot y>0\},\label{eq:pos}\\
 \mathcal{E}_S&=\{e\in\mathcal{M}_S\mid e^2=K_S\cdot e=-1\}.\label{eq:exc}
\end{align}
\begin{definition}\label{def:admissible}
For two toric presentations $S,T$ with the same number $n$ of components, an \emph{isometry with a boundary correspondence} is a triple
$(g,\eta,h)$ of a Picard lattice isometry $g:\Pic(Y_T)\to\Pic(Y_S)$, a sign $\eta\in\{\pm1\}$, and a cyclic shift $h\in\Z/n\Z$ satisfying
\[
                 g(D^T_j)=D^S_{\eta j+h}\qquad(j\in\Z/n\Z).
\]
We call the triple \emph{admissible} if $g(\mathcal{P}_T)=\mathcal{P}_S$ and $g(\mathcal{E}_T)=\mathcal{E}_S$,
and write $\widehat{\Adm}(S,T)$ for the set of all such triples.
We say that the isometry \emph{preserves the boundary orientation} when its sign is $\eta=1$, and write $\Adm(S,T)\subset\widehat{\Adm}(S,T)$ for the set of admissible ones of this form.
\end{definition}
When an operation $S\to T$ is followed by $T\to U$, the lattice actions compose in the order $\Pic(Y_U)\to\Pic(Y_T)\to\Pic(Y_S)$,
and the boundary correspondences compose as $(\eta,h)(\eta',h')=(\eta\eta',h+\eta h')$.
Since the boundary component classes $D^S_j$ are linearly independent, $(g,\eta)$ determines $h$ uniquely, and in particular an element of $\Adm(S,T)$ is determined by $g$ alone.

\subsection{Elementary operations and their lattice actions}
A \emph{star subdivision} inserts the primitive vector $u+w$ between two adjacent rays $u,w\in\Sigma(1)$ of the fan $\Sigma$ of a toric presentation $S$.
Since the new boundary component class $B_{u+w}=d_{u+w}$ has square $-1$ and the component has no interior blowup points, putting it first in the contraction order naturally identifies the Picard lattice after subdivision with the original $\Pic(Y_S)$.
Conversely, an \emph{inverse of a star subdivision} deletes a ray $u'\in\Sigma(1)$ and its contraction when the ray is the sum of its two neighbors, its boundary component is to be contracted and has no interior blowup points,
and after deleting $u'$ and its contraction the component contracted at each step of the remaining sequence still has square $-1$.

Fix a label $k\in I$ and set $v=v_k\in\Sigma(1)$. First perform star subdivisions if necessary so that $\Sigma$ contains $-v$.
For real $a$, write $[a]_+=\max(a,0)$ and define the piecewise-linear map $T_v:N\to N$ by
\begin{equation}\label{eq:shear}
 T_v(u)=u+[\det(u,v)]_+v
\end{equation}
to specify the image of each ray $u\in\Sigma(1)$.
Change the assignment for label $k$ alone to $v'_k=-v$, and assign each other label $i\in I\setminus\{k\}$ to $v'_i=T_v(v_i)$. Send the list of boundary components to be contracted and the starting point to their images under $T_v$.
We call this operation \emph{mutation} at label $k$.
Marking the classes of the mutated toric presentation $S'$ with primes
and setting $F_v=\sum_{u\in\Sigma(1)}[\det(u,v)]_+d_u$, we obtain the isometry of Picard lattices before contraction $\Pic(\widetilde{Y}_{S'})\to\Pic(\widetilde{Y}_S)$ given for each $i\in I$ and each $u\in\Sigma(1)$ by
\begin{gather}
 E'_k\longmapsto F_v-E_k,\qquad E'_i\longmapsto E_i\quad(i\ne k),\label{eq:mutE}\\
 d'_{T_v(u)}\longmapsto d_u+
 \begin{cases}
  -E_k&(u=v),\\
  F_v-E_k&(u=-v),\\
  0&(u\ne \pm v)
 \end{cases}\label{eq:mutD}.
\end{gather}
The relations among adjacent rays give $F_v\cdot d_{\pm v}=1$, intersection $0$ with the other $d_u$, and $F_v^2=0$.
Substituting these identities shows that the formulas above preserve the intersection form and send $B'_{T_v(u)}$ to $B_u$. The correction term in $d'_{T_v(u)}$ also cancels the change in the linear relations due to $T_v$.
A second mutation at the same label $k$ followed by an $\mathrm{SL}(N)$ transformation gives the inverse, so an isometry $\Pic(Y_{S'})\to\Pic(Y_S)$ of the Picard lattices after contraction is also induced.

We also allow simultaneous application of a linear isomorphism in $\mathrm{SL}(N)$ to all the rays $u\in\Sigma(1)$ and $v_i$ ($i\in I$) (an $\mathrm{SL}(N)$ transformation),
permutation of the label set $I$, cyclic reindexing of the ray list,
change of the boundary starting point (giving $(1,h)$ for the boundary correspondence), and change of the contraction order that preserves the remaining rays and starting point and contracts a class of square $-1$ at every step.
A \emph{reversal of orientation} combines an orientation-reversing lattice isomorphism (of determinant $-1$) with reversal of the ray list. This operation reverses the boundary orientation and gives the boundary correspondence $(-1,0)$.
The other elementary operations give the boundary correspondence $(1,0)$.
We refer to these operations collectively as \emph{elementary operations}. For a finite sequence $w:S\to T$ of elementary operations that can be performed in order,
write $w^*=(g_w,\eta_w,h_w)$ for the triple obtained by composing the isometries with a boundary correspondence induced by its operations in order.

\section{Combinatorial Sarkisov factorization}\label{sec:algorithm}
\subsection{Matching node blowups and extension to Picard lattices before contraction}
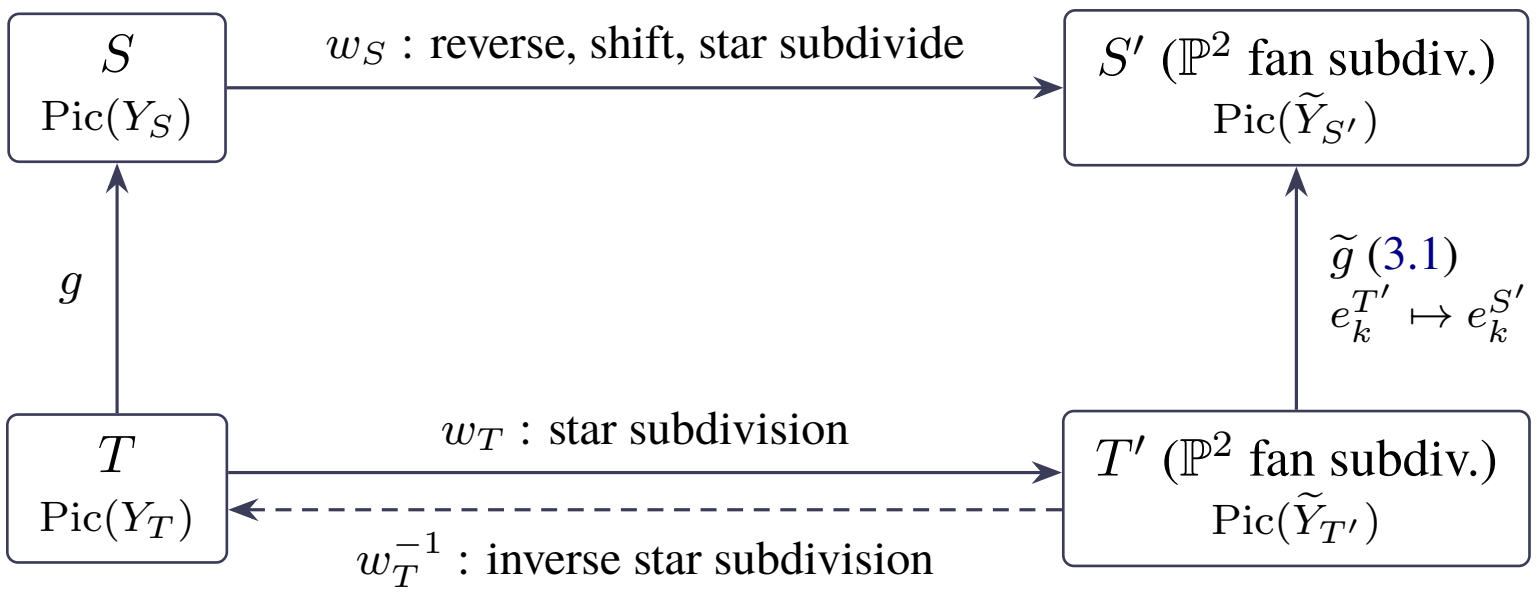
\begin{figure}
\centering
\begin{tikzpicture}[paper diagram]

\node[paper box] (S) at (0,2.20) {$S$\\[-1pt]{\scriptsize $\Pic(Y_S)$}};
\node[paper box] (Sp) at (7.80,2.20) {$S'$ ($\PP^2$ fan subdiv.)\\[-1pt]{\scriptsize $\Pic(\widetilde{Y}_{S'})$}};
\node[paper box] (T) at (0,-0.45) {$T$\\[-1pt]{\scriptsize $\Pic(Y_T)$}};
\node[paper box] (Tp) at (7.80,-0.45) {$T'$ ($\PP^2$ fan subdiv.)\\[-1pt]{\scriptsize $\Pic(\widetilde{Y}_{T'})$}};

\draw[paper arrow] (S.east)--(Sp.west)
  node[midway,above=2pt,paper label]{$w_S$ : reverse, shift, star subdivide};
\draw[paper arrow] ([yshift=3pt]T.east)--([yshift=3pt]Tp.west)
  node[midway,above=2pt,paper label]{$w_T$ : star subdivision};
\draw[paper arrow,densely dashed] ([yshift=-4pt]Tp.west)--([yshift=-4pt]T.east)
  node[midway,below=2pt,paper label]{$w_T^{-1}$ : inverse star subdivision};

\draw[paper arrow] (T.north)--(S.south)
  node[midway,left=4pt,paper label]{$g$};
\draw[paper arrow] (Tp.north)--(Sp.south)
  node[midway,right=4pt,paper label,align=left]{$\widetilde{g}$ \eqref{eq:extend}\\{\scriptsize $e_k^{T'}\mapsto e_k^{S'}$}};
\end{tikzpicture}
\caption{Matching the boundary contractions and extending to the Picard lattices before contraction by Lemma~\ref{lem:reduction}. Add star subdivisions to the source and target to match the sequences of blowups at nodes,
and extend $g$ to $\widetilde{g}:\Pic(\widetilde{Y}_{T'})\to\Pic(\widetilde{Y}_{S'})$.}
\label{fig:align-step}
\end{figure}

We prove Theorem~\ref{main:alg} in this section.
For every toric presentation $S$, reading the boundary contractions in reverse order shows that the boundary cycle of the surface $\widetilde{Y}_{S,c}$ before contraction is obtained from the boundary $D_S$ (an oriented $n$-component cycle) by finitely many blowups at nodes.
Writing $e_1^S,\ldots,e_m^S$ for the total transforms in $\Pic(\widetilde{Y}_S)$ of the classes of the boundary components contracted at each step, we have $e_k^S\cdot e_{k'}^S=-\delta_{kk'}$ and
\[
 \Pic(\widetilde{Y}_S)=\Pic(Y_S)\oplus\bigoplus_{k=1}^m\Z e_k^S,\qquad
 K_{\widetilde{Y}_S}=K_S+\sum_{k=1}^m e_k^S.
\]
Write $\widetilde{\mathcal{M}}_S,\widetilde{\mathcal{P}}_S,\widetilde{\mathcal{E}}_S$ for the monoid, the component of the positive cone, and the set of positive numerical exceptional classes, respectively, in $\Pic(\widetilde{Y}_S)$ for the toric presentation without boundary contractions.
When the sequences of blowups at nodes for two toric presentations $S',T'$ with boundary correspondence $(\eta,h)=(1,0)$ agree, starting from the oriented $n$-component cycle and reading the boundary contractions in reverse order,
match the corresponding exceptional classes by $e_k^{T'}\leftrightarrow e_k^{S'}$ ($k=1,\ldots,m$).
Then the isometry $g:\Pic(Y_{T'})\to\Pic(Y_{S'})$ extends uniquely to an isometry $\widetilde{g}:\Pic(\widetilde{Y}_{T'})\to\Pic(\widetilde{Y}_{S'})$ of Picard lattices before contraction by
\begin{equation}\label{eq:extend}
 \widetilde{g}\!\left(x+\sum_{k=1}^m t_k e_k^{T'}\right)=g(x)+\sum_{k=1}^m t_k e_k^{S'}
 \qquad(x\in\Pic(Y_{T'}),\ t_k\in\Z)
\end{equation}
and the extension sends each strict transform $B_u^{T'}$ to the corresponding $B_{u'}^{S'}$.
For a pair $(S',T')$ with matching sequences of node blowups, performing $1$ star subdivision on each side between the corresponding adjacent rays
adds a pair of corresponding exceptional classes, $1$ on each side, while preserving $\Pic(Y_{S'}),\Pic(Y_{T'})$ and $g$, and the added star subdivision on the target side can be undone by the inverse of a star subdivision (Figure~\ref{fig:align-step}).

\begin{lemma}[Preservation of admissibility]\label{lem:positive}
The isometry induced by each elementary operation is admissible. Moreover, for an admissible isometry $g:\Pic(Y_{T'})\to\Pic(Y_{S'})$ between a pair $(S',T')$ with matching sequences of blowups at nodes obtained by reversing the boundary contractions,
the extension $\widetilde{g}:\Pic(\widetilde{Y}_{T'})\to\Pic(\widetilde{Y}_{S'})$ \eqref{eq:extend} to the Picard lattices before contraction is also admissible.
\end{lemma}
\begin{proof}
The contraction projection \eqref{eq:projection} maps the additive monoid \eqref{eq:monoid} onto the monoid after contraction,
and $\pi_S^*$ in the other direction preserves monoid membership. Hence $x\in\mathcal{M}_S\iff\pi_S^*(x)\in\widetilde{\mathcal{M}}_S$, and $\mathcal{E}_S,\mathcal{P}_S$ are the respective inverse images of $\widetilde{\mathcal{E}}_S,\widetilde{\mathcal{P}}_S$ under $\pi_S^*$.
Choose a configuration $c$ of distinct interior points and work on the surface $\widetilde{Y}_{S,c}$.
Each $B_u$ ($u\in\Sigma(1)$) and each $E_i$ ($i\in I$) is an irreducible curve on $\widetilde{Y}_{S,c}$,
and $K=-\sum_{u\in\Sigma(1)} B_u$ is the canonical class.
Use star subdivisions if necessary to pass to a subdivision of the fan of $\PP^2$, and let $\ell$ be the total transform of the line class on $\PP^2$.
The class $\ell$ is a linear combination of $\{B_u,E_i\}$ with nonnegative integer coefficients, is nef, and satisfies $\ell\cdot(-K)=3>0$.
If a numerical exceptional class $e\in\Pic(\widetilde{Y}_S)$ belongs to the monoid $\widetilde{\mathcal{M}}_S$, then $e\cdot\ell\geq0$,
and Friedman's criterion \cite[Lemma~2.4(i)]{friedman} (cf.\ \cite[Lemma~2.13]{ghkmod}) implies that $e$ is effective on $\widetilde{Y}_{S,c}$.
Conversely, separating the irreducible components $B_u,E_i$ from an effective divisor $D$ leaves components that meet all of them nonnegatively, so the class of $D$ belongs to $\widetilde{\mathcal{M}}_S$.
Hence for any nef divisor $H$ with $H\cdot(-K)>0$ on $\widetilde{Y}_{S,c}$ and any numerical exceptional class $e\in\Pic(\widetilde{Y}_S)$,
\cite[Lemma~2.4(i)]{friedman} again gives
\begin{equation}\label{eq:exc-crit}
 e\in\widetilde{\mathcal{E}}_S
 \ \Longleftrightarrow\ e\text{ is effective on }\widetilde{Y}_{S,c}\text{}
 \ \Longleftrightarrow\ e\cdot H\geq0.
\end{equation}

For mutation, the fiber class $F_v=\sum_{u\in\Sigma(1)}[\det(u,v)]_+d_u$ is a nef divisor on $\widetilde{Y}_{S,c}$ with $F_v\cdot(-K)=2>0$.
If we set $F'_v=\sum_{u'\in\Sigma'(1)}[\det(u',v)]_+d'_{u'}$ in the same direction $v$ for the mutated fan, the lattice action of mutation sends $F'_v$ to $F_v$ and hence sends $\widetilde{\mathcal{E}}_{S'}$ to $\widetilde{\mathcal{E}}_S$ by \eqref{eq:exc-crit}.
Since $F_v$ is a nonzero isotropic class on the boundary of the positive cone, $\widetilde{\mathcal{P}}_{S'}$ is also sent to $\widetilde{\mathcal{P}}_S$, and by $\pi_S^*$ the sets $\mathcal{E}_{S'},\mathcal{P}_{S'}$ are likewise sent to $\mathcal{E}_S,\mathcal{P}_S$. For the other elementary operations this is clear because they preserve the generating set $A_S$ and the intersection form.

Next consider the extension \eqref{eq:extend}. The pullback $H=\pi_{S'}^*H_0\in\Pic(\widetilde{Y}_{S'})$ of an ample divisor $H_0$ on $Y_{S',c}$ is nef and
satisfies $H\cdot(-K_{\widetilde{Y}_{S'}})=H_0\cdot D_{S',c}>0$.
Writing a numerical exceptional class as $z=x+\sum_{k=1}^m t_k e_k^{S'}$ ($x\in\Pic(Y_{S'})$, $t_k\in\Z$), we have $z\cdot H=x\cdot H_0$ because $H\cdot e_k^{S'}=0$.
If all $t_k$ are $0$, then $z=x\in\Pic(Y_{S'})$ and we reduce to the criterion in $\Pic(Y_{S'})$.
If $x=0$, then $z\cdot H=0$, so $z\in\widetilde{\mathcal{E}}_{S'}$ by \eqref{eq:exc-crit}.
In the remaining case $x\ne0$ and $x^2=\sum_k t_k^2-1\geq0$, and $H_0^2>0$ and the signature imply $x\cdot H_0\ne0$, so
by \eqref{eq:exc-crit}, $z\in\widetilde{\mathcal{E}}_{S'}$ is equivalent to $x\cdot H_0>0$, that is, to $x$ lying in the closure of the positive cone component determined by $\mathcal{P}_{S'}$.
For a class $y=x+\sum_k t_k e_k^{S'}$ with $y^2>0$, the projection $x$ also determines the component of the cone since $x^2=y^2+\sum_k t_k^2>0$, so \eqref{eq:extend} sends $\widetilde{\mathcal{P}}_{T'}$ to $\widetilde{\mathcal{P}}_{S'}$ and $\widetilde{\mathcal{E}}_{T'}$ to $\widetilde{\mathcal{E}}_{S'}$.
\end{proof}

\begin{lemma}[Matching node blowups and reduction to subdivisions of fans of $\PP^2$]\label{lem:reduction}
For two toric presentations $S,T$ and $(g,\eta,h)\in\widehat{\Adm}(S,T)$,
there exist a sequence of elementary operations $w_S:S\to S'$ on the source (with reversal of orientation only if $\eta=-1$) and a sequence of star subdivisions $w_T:T\to T'$ on the target satisfying the following.
\begin{enumerate}
 \item Setting $g'=g_{w_S}^{-1}\circ g\circ g_{w_T}:\Pic(Y_{T'})\to\Pic(Y_{S'})$, we have $(g',1,0)\in\Adm(S',T')$.
 \item The sequences of blowups at nodes obtained by reversing the boundary contractions of $S'$ and $T'$ agree, and the extension $\widetilde{g}:\Pic(\widetilde{Y}_{T'})\to\Pic(\widetilde{Y}_{S'})$ \eqref{eq:extend} of $g'$ to the Picard lattices before contraction is admissible.
 \item Each fan of $S',T'$ is obtained by star subdivisions of some fan of $\PP^2$.
\end{enumerate}
Writing $w_T^{-1}:T'\to T$ for the sequence of inverses of the star subdivisions in $w_T$ in reverse order, for any sequence $w':S'\to T'$ of elementary operations realizing $(g',1,0)$,
the concatenation $w_S w' w_T^{-1}:S\to T$ realizes $(g,\eta,h)$.
\end{lemma}
\begin{proof}
First, reversing the orientation of the source $S$ if needed (only when $\eta=-1$) and changing the boundary starting point if needed gives (1), with admissibility preserved by Lemma~\ref{lem:positive}.
Next, read the boundary contractions of $S,T$ in reverse order, compare the two sequences of blowups at nodes starting from the oriented $n$-component cycle, and add a star subdivision at the corresponding corner on the other side whenever a node blowup occurs only on one side.
After finitely many star subdivisions the sequences of node blowups agree, and Lemma~\ref{lem:positive} makes the extension $\widetilde{g}$ admissible, giving (2).
Construct a common star subdivision of the fan of $S'$ and a suitable fan of $\PP^2$, and perform the star subdivisions needed on $S'$ at the corresponding corners on both sides in order.
Similarly, applying a common subdivision of the fan of $T'$ and a fan of $\PP^2$ on both sides gives (3) while preserving (1) and (2).
Since $w_T$ consists only of star subdivisions, it can be undone by inverses of star subdivisions.
\end{proof}

\begin{corollary}[Admissibility from the boundary {\cite[Prop.~3.3]{friedman}}]\label{cor:auto}
Let $(g,\eta,h)$ be an isometry with a boundary correspondence between two toric presentations $S,T$, and write $B=(D_i^S\cdot D_j^S)_{i,j\in\Z/n\Z}$ for the common intersection matrix of the boundary components.
If $B$ has a positive eigenvalue or the boundary sum $\delta$ satisfies $\delta^2\geq0$, then $(g,\eta,h)$ is admissible.
\end{corollary}
\begin{proof}
Suppose $B$ has a positive eigenvalue. Since the boundary is connected and the off-diagonal entries of $B$ are nonnegative,
the Perron--Frobenius theorem and rational approximation allow us to choose an integer vector $a=(a_i)_{i\in\Z/n\Z}$ with $a_i>0$ and $(Ba)_i>0$.
Since the divisor $H=\sum_i a_i D_i$ is nef on $Y_{S,c}$ and satisfies $H^2>0$ and $H\cdot(-K)>0$, \eqref{eq:exc-crit} (applied to the pullback $\pi_S^*H$ before contraction) shows that a numerical exceptional class $e\in\Pic(Y_S)$ lies in $\mathcal{E}_S$ if and only if $H\cdot e\geq0$.
Since $g$ matches $H$ on the two sides, it sends $\mathcal{P}_T,\mathcal{E}_T$ to $\mathcal{P}_S,\mathcal{E}_S$.
In the remaining case $B$ is negative semidefinite and $\delta^2=0$, and $\delta$ is a nef divisor orthogonal to all $D_j$.
As in \cite[Prop.~3.3]{friedman}, $(K-e)\cdot\delta=-1<0$ implies that every numerical exceptional class is effective and hence positive, and $g$ is admissible because the nonzero isotropic class $\delta$ characterizes the closure of the positive cone component determined by $\mathcal{P}_S$.
\end{proof}
For example, if we blow up $8,1,1$ distinct smooth points, respectively, on the three sides of the coordinate triangle in $\PP^2$,
then $\delta^2=-1$ while $H=D_1+4D_2+4D_3$ meets the three components with intersection numbers $1,5,5$, respectively, so this is the first case.

\subsection{The target line class and the two degrees}
Start with the pair $(S',T';\widetilde{g})$ obtained in Lemma~\ref{lem:reduction} (we simplify notation by writing $S,T$ for $S',T'$ and work with the Picard lattices $\Pic(\widetilde{Y}_T)\to\Pic(\widetilde{Y}_S)$ before contraction).
On the target $T$, let $\ell_T\in\Pic(\widetilde{Y}_T)$ be the total transform of the line class on $\PP^2$.
After each elementary operation on the source or simultaneous star subdivision on both sides, use the same notation $\widetilde{g}:\Pic(\widetilde{Y}_T)\to\Pic(\widetilde{Y}_S)$ for the admissible isometry updated by composition with the lattice action of that operation,
and set $H=\widetilde{g}(\ell_T)$ on the current source.
We have $H^2=1$ and $K\cdot H=-3$.
For the source, specify a fan with reference surface the projective plane $\PP^2$ or a Hirzebruch surface $\FF_k$ $(k\geq0)$,
and record the subdivision from that fan to the current fan. Below, \emph{centers}
refer collectively to the blowup centers at boundary nodes (also called corners) in this subdivision and at the interior points $i\in I$.
Write $e_p$ for the total transform of the exceptional class of each center $p$, and set its multiplicity to $m_p=H\cdot e_p$.
By Lemma~\ref{lem:positive}, $\widetilde{g}^{-1}(e_p)$ is a positive numerical exceptional class.
Hence its intersection number $m_p$ with $\ell_T$ is nonnegative.

In the plane case, call the intersection number $d=H\cdot\ell$ with the total transform of the line class $\ell$ the plane degree.
Since $H$ and $\ell$ belong to the same connected component of the positive cone, we have $d>0$ and
\begin{equation}\label{eq:plane}
 H=d\ell-\sum_p m_p e_p,\qquad
 \sum_p m_p^2=d^2-1,\qquad \sum_p m_p=3d-3 .
\end{equation}
When the reference surface is $\FF_k$, write $C,f$ for the total transforms of the toric section of self-intersection $-k$ and of the fiber class, respectively.
We have $C\cdot f=1$ and $f^2=0$, and the other toric section is $C+kf$.
If $k>0$, call $C$ the \emph{negative section} and $C+kf$ the \emph{positive section}.
If we write $H=bC+af-\sum_p m_p e_p$, the fiber degree is $b=H\cdot f>0$.
The total transform of the section $C$ is a linear combination of strict transforms of boundary components and exceptional classes with nonnegative integer coefficients, each having nonnegative intersection with $H$, so $H\cdot C=a-kb\geq0$, that is, $a\geq kb$.
Since the canonical class is $K=-2C-(k+2)f+\sum_p e_p$, the identities $H^2=1$ and $K\cdot H=-3$ give
\begin{equation}\label{eq:ruled}
 \sum_p m_p^2=2ab-kb^2-1,\qquad
 \sum_p m_p=2a+(2-k)b-3.
\end{equation}
To compare the two degrees, assign to each state a pair of natural numbers $(W,M)\in\N^2$ by
\begin{equation}\label{eq:order}
  (W,M)=
  \begin{cases}
    (2d,\ \sum_p m_p)&\text{plane},\\
    (3b,\ \sum_p m_p)&\text{ruled surface}
  \end{cases}
\end{equation}
and order the pairs lexicographically. Here $W$ is $6$ times the Sarkisov degree for birational maps of surfaces \cite[§2, Thm.~2.24]{ksc}.

\subsection{Choice of centers and descent}
Of all the centers, call the points blown up directly on the reference surface \emph{proper points} and the points blown up on a previous exceptional curve \emph{infinitely near points}.
For a boundary corner, this is the intersection of the boundary components corresponding to two adjacent rays in the fan of the reference surface, and for an interior point $i\in I$, this is the case in which $v_i$ generates a ray of that fan.
The intersection of the strict transform of a boundary component with $H$ is $0$ or $1$. On the target, the corresponding component meets $\ell_T$ with intersection number $1$ if it is the strict transform of a boundary component of $\PP^2$ (one of the three rays of its fan), and is orthogonal to it if it corresponds to an inserted ray.
Expressing the strict transform of a boundary component as the total transform minus the contributions of centers blown up later, we see that if further centers lie over a corner center,
the original center's multiplicity is at least the sum of the multiplicities of the centers lying on it (the proximity inequality for multiplicities).
Hence the multiplicity of an infinitely near point is at most that of its image, a proper point on the reference surface.

\begin{figure}
\centering
\begin{tikzpicture}[paper diagram,y=.80cm,
  branch/.style={paper box,text width=4.25cm,minimum height=1.44cm}]
\node[paper box] (in) at (-2,0) {Input $(S,T;g,\eta,h)$\\Use Lemma~\ref{lem:reduction} to refine both fans over $\PP^2$};
\node[paper decision] (plane) at (-2,-2) {Check the plane degree $d$};
\node[paper result] (end) at (4.65,-2) {\textbf{Finish}\\Match the $N$ basis, labels, and contraction order.\\Undo target star subdivisions};
\node[paper box] (pivot) at (-2,-4) {Choose a proper point with $3m_p>d$\\Use $\FF_1$ for a corner, $\FF_0$ for an interior point};
\node[paper decision] (sect) at (-2,-6.45) {Is there a center with $2m_p>b$\\on a section of the ruled surface?};
\node[paper box] (sp) at (4.2,-6.45) {Elementary transformation on section\\$M$ decreases};
\node[paper decision] (count) at (-2,-8.65) {Count the centers with $2m_p>b$\\on the two fibers};
\node[branch] (zero) at (-5.25,-11.6) {Swap the two factors\\of $\FF_0=\PP^1\times\PP^1$, or\\pass from $\FF_1$ to the plane};
\node[branch] (one) at (0,-11.6) {To $\FF_0$ by tracking $1$ point.\\Swap the factors of $\PP^1\times\PP^1$,\\then via $\FF_1$ to the plane};
\node[branch] (two) at (5.25,-11.6) {To $\FF_0$ by tracking $2$ points.\\Swap the factors of $\PP^1\times\PP^1$,\\elementary transforms at $2$ points, swap again};
\node[paper box] (back) at (0,-14.25) {Repeat with the new reference surface\\Check $d$ on the plane or the sections on a ruled surface};
\draw[paper arrow] (in)--(plane);
\draw[paper arrow] (plane.east)--node[paper label,above]{$d=1$}(end.west);
\draw[paper arrow] (plane.south)--node[paper label,right]{$d>1$}(pivot.north);
\draw[paper arrow] (pivot.south)--(sect.north);
\draw[paper arrow] (sect.east)--node[paper label,above]{yes}(sp.west);
\draw[paper arrow] (sp.north) -- ++(0,.68) -| ([xshift=1.1cm]sect.north);
\draw[paper arrow] (sect.south)--node[paper label,right]{no}(count.north);
\coordinate (fork) at (-2,-9.9);
\draw[paper line] (count.south)--(fork);
\draw[paper line] (zero.north |- fork)--(two.north |- fork);
\foreach \dest/\n in {zero/0,one/1,two/2}
  \draw[paper arrow] (\dest.north |- fork)--node[paper label,right]{$\n$}(\dest.north);
\draw[paper line] (zero.south) -- ++(0,-.55) coordinate (joinleft) -| (two.south);
\draw[paper line] (one.south)--(one.south |- joinleft);
\draw[paper arrow] (one.south |- joinleft)--(back.north);
\end{tikzpicture}
\caption{Iteration of the factorization. In the three lower branches, $W$ decreases after the operations in the branch are completed.
In the section branch, $W$ stays constant and $M$ decreases. Blue backgrounds indicate decisions and the pink frame marks termination.}\label{fig:descent}
\end{figure}
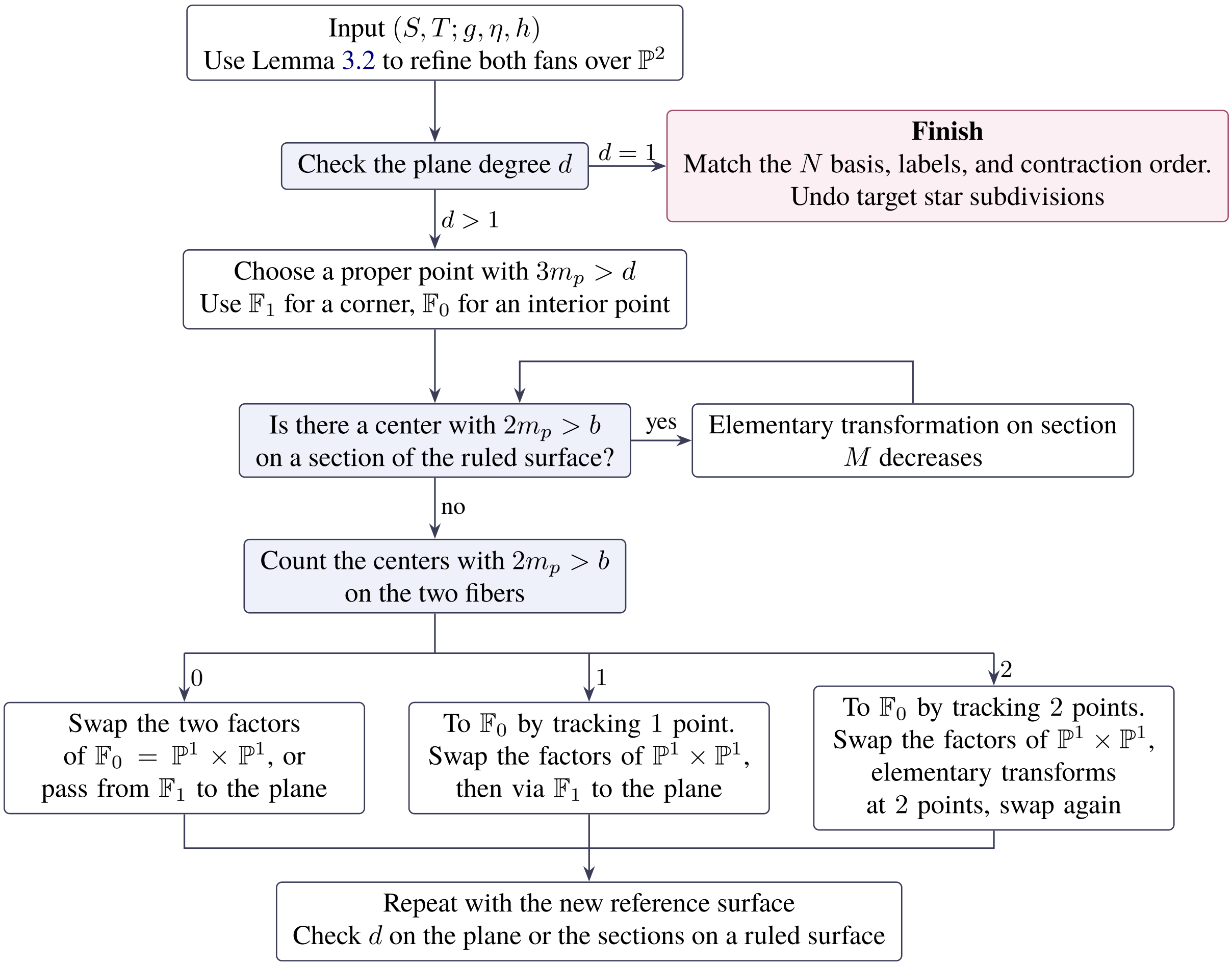

Figure~\ref{fig:descent} shows the descent procedures for the plane and for ruled surfaces.

\begin{proposition}[Descent from the plane]\label{prop:plane}
If $d>1$, there exists a proper point $p$ with $3m_p>d$.
For this $p$, finitely many elementary operations change the reference surface to $\FF_1$ (if $p$ is a corner) or $\FF_0$ (if $p$ is an interior point),
giving a ruled-surface state whose new fiber class corresponds to $\ell-e_p$ and whose fiber degree $b'=d-m_p$
satisfies $0<3b'<2d$.
\end{proposition}
\begin{proof}
If $3m_p\leq d$ for all $p$, then
$3\sum_p m_p^2\leq d\sum_p m_p$, and substituting \eqref{eq:plane} gives $3(d^2-1)\leq d(3d-3)$, that is, $d\leq1$.
Use the proximity inequality to pass to proper points and choose the first proper point $p$ satisfying $3m_p>d$, ordering the corners by insertion order and then the interior points by label.
If $p$ is a corner, change the subdivision order from the reference fan to blow up $p$ first, and use the resulting $\FF_1$ as the new reference surface.
If $p$ is an interior point $i$, add $-v_i$ by star subdivisions at corresponding corners on both sides if $-v_i$ is absent from the fan, and mutate at $i$. On $\FF_0$, choose $\ell-e_p$ as the new fiber class.
In the corner case the fiber class is also $\ell-e_p$, so $b'=H\cdot(\ell-e_p)=d-m_p$.
Since $m_p^2\leq d^2-1$ we have $b'>0$, and $3m_p>d$ gives $3b'<2d$.
\end{proof}

On the ruled surface $\FF_k$, first choose a proper point of maximal multiplicity on the two sections, and perform an elementary transformation there if $2m_p>b$.
Break ties by giving priority to corners in insertion order, followed by interior points in label order.
If a corner is chosen, change the subdivision order of the fan, and if an interior point is chosen, mutate at its label.
The fiber degree stays $b$, but the multiplicity $m_p$ of the chosen center becomes $b-m_p$,
so the new sum of multiplicities is $M+b-2m_p<M$.
The operation at the negative section increases $k$ by $1$, and the operation at the positive section for $k>0$ decreases it by $1$.
For $k=0$ the two sections are symmetric.

If neither section has a proper point with $2m_p>b$, the centers satisfying this inequality are confined to interior points on the two toric fibers.
Indeed, for an infinitely near point, following the proximity inequalities leads to a corner (proper point) satisfying the same inequality, but all corners of the fan of the reference surface lie on sections.
Since the sum of multiplicities at distinct proper points on one fiber is at most $b$,
each fiber has at most one proper point with $2m_p>b$.
The procedure branches according to this count.

\begin{proposition}[Descent from a ruled surface]\label{prop:exit}
Suppose that every proper point on the two sections satisfies $2m_p\leq b$.
\begin{enumerate}
\item If neither fiber has a proper point with $2m_p>b$, then
either $k=0,\ a<b$ or $k=1,\ 2a<3b$.
In the first case, exchange the two factors of $\FF_0=\PP^1\times\PP^1$ (interchanging the roles of $C$ and $f$) to obtain a ruled-surface state of fiber degree $b'=a$,
and in the second, view the negative section $C$ of $\FF_1$ as the exceptional class of the blowup of a corner of $\PP^2$ to obtain a plane state with line class $\ell=C+f$ and plane degree $d'=a$.
\item If exactly one proper point on the two toric fibers satisfies $2m_p>b$,
finitely many elementary operations give a plane state of plane degree $d'$ satisfying $2d'<3b$.
If exactly two do, finitely many elementary operations give an $\FF_0$ state of fiber degree $b'$ satisfying $b'<b$.
\end{enumerate}
\end{proposition}
\begin{proof}
In (1), substituting \eqref{eq:ruled} into $2\sum_p m_p^2\leq b\sum_p m_p$ gives
$2a<(k+2)b$. Since $kb\leq a$, we have $k\leq1$, and the claim follows in each case.

In (2), repeatedly choose a proper point of maximal multiplicity on the positive section and perform an elementary transformation, $k$ times in total, to change the reference surface from $\FF_k$ to $\FF_0$.
If no proper point remains on the positive section, perform a star subdivision on both sides at the corner immediately following the positive section.
The new exceptional class is orthogonal to the target line class $\ell_T$, so the elementary transformation can be performed at this proper point of multiplicity $0$.
Let $m_1,\ldots,m_k$ be the multiplicities of the centers chosen in order in these $k$ operations.
The intersection numbers of the two fiber classes of the resulting $\FF_0$ with $H$ are $b$ and $a_0=a-\sum_{j=1}^k m_j$.
After each operation, record the fiber corresponding to each original center with $2m_p>b$. A proper point of at least the original multiplicity remains on that fiber,
so at the end we can choose a center again using this condition.

Let $t\in\{1,2\}$ be the number of tracked fibers, and let $s_t$ be the sum of the multiplicities of the centers initially chosen on them.
Since the strict transform of the initial positive section meets $H$ with intersection number $0$ or $1$, the sum of the multiplicities of the centers on this section is at least $a-1$ (including infinitely near points).
The sum $\sum_{j=1}^k m_j$ of multiplicities chosen in succession on the positive section equals the sum of the $k$ largest multiplicities on the initial section (padding with $0$ as needed).
This lower bound and \eqref{eq:ruled} give
\begin{equation}\label{eq:exit}
                 2(a_0-s_t)<(2-t)b.
\end{equation}
For $b\geq2$, use $bm_p-2m_p^2\geq0$ for each term with $2m_p\leq b$, and sum the largest $k$ terms on the positive section separately from the remaining terms there.
For $b=1$, all multiplicities on the positive section are $0$, so $a\leq1$. Every multiplicity satisfying $2m_p>1$ is $1$,
and the sum of squares $t=2a-k-1>0$ in \eqref{eq:ruled} gives $(a,k,t)=(1,0,1)$, yielding \eqref{eq:exit}.
After exchanging the two factors of $\FF_0=\PP^1\times\PP^1$ to make the tracked fibers sections, if $t=1$ perform an elementary transformation at the reselected proper point to reach $\FF_1$,
then contract the negative section to obtain a state with reference surface $\PP^2$. If we write $m'$ for the reselected multiplicity, the plane degree is $d'=a_0+b-m'$,
and $m'\geq s_1$ and \eqref{eq:exit} give $2d'<3b$.
If $t=2$, let $m'_1,m'_2$ be the multiplicities of the two reselected points. After an elementary transformation at the center on one section gives $\FF_1$,
perform another at the center still on the other section with multiplicity $m'_2$, return to $\FF_0$, and exchange the two factors again to obtain
the new fiber degree $b'=a_0+b-m'_1-m'_2<b$.
\end{proof}

\begin{remark}[Relation to Lutz's descent]\label{rem:lutz}
The pair $(W,M)$ and the branches for the plane and ruled surfaces follow Lutz \cite[Appendix, Defs.~A.5, A.10, Prop.~A.11]{lutz}.
In Case C of Proposition A.11, however, Cases A and B are applied on the assumption that one or two base points of multiplicity greater than $b/2$ remain after passing from $\FF_k$ to $\FF_0$.
An elementary transformation at a center of multiplicity $m<b/2$ produces a center of multiplicity $b-m>b/2$ for the inverse transformation.
Confinement of the operation to one fiber therefore does not imply a bound of one or two when infinitely near points are included.
In this paper we compute each multiplicity $\widetilde{g}(\ell_T)\cdot e_p$ from the admissible isometry and track only the fibers chosen at the outset.
By \eqref{eq:exit}, the degree can be lowered at the one or two chosen centers even if other centers exceed multiplicity $b/2$ in the course of the procedure.
\end{remark}

\subsection{Recovery of the lattice action at plane degree \texorpdfstring{$1$}{1}}\label{sec:algorithm-termination}
Thus, except at termination, completing the sequence of operations in the chosen branch strictly decreases the pair $(W,M)\in\N^2$ of \eqref{eq:order}.
Since the lexicographic order on $\N^2$ is well-founded, the procedure terminates at plane degree $d=1$.
By \eqref{eq:plane}, all $m_p$ are $0$, and $\widetilde{g}(\ell_T)=\ell$.
The orthogonal complement $\ell^\perp$ is a negative definite unimodular lattice with basis the exceptional classes $(e_p)_p$ of all centers ($e_p\cdot e_q=-\delta_{pq}$).
Hence $\widetilde{g}$ is a signed permutation of these basis elements.
Since the canonical class is $-3\ell+\sum_p e_p$ and $\widetilde{g}$ preserves it, all signs are positive.

Comparing the intersection numbers of each strict transform of a boundary component with $e_p$ identifies the rays carrying interior points and
the positions of the rays inserted by subdivisions at corners. This correspondence determines the $\mathrm{SL}(N)$ transformation and the label permutation.
After matching the cyclic indexing of the ray list and the contraction order with the target, concatenate the operations recorded during descent with the terminal $\mathrm{SL}(N)$ transformation, label permutation, and changes of contraction order
to obtain a sequence realizing $(g',1,0)$ of Lemma~\ref{lem:reduction} (with no reversal of orientation).
Finally, undoing the target star subdivisions as in Lemma~\ref{lem:reduction} by the inverses of star subdivisions proves Theorem~\ref{main:alg}.

\begin{figure}
\centering
\begin{tikzpicture}[fan diagram]
\begin{scope}[shift={(0,0)}]
  \draw[fgrid] (0,0) circle (1.22);
  \draw[faxis] (-1.35,0)--(1.35,0);
  \draw[faxis] (0,-1.35)--(0,1.35);
  \draw[ray] (0,0)--(1.22,0);
  \draw[ray] (0,0)--(0,1.22);
  \draw[ray] (0,0)--(-1.22,0);
  \draw[ray] (0,0)--(0,-1.22);
  \draw[orig] (1.22,0) circle (3.6pt);
  \draw[orig] (1.22,0) circle (5.5pt);
  \fill[figureInk] (1.22,0) circle (1.15pt);
  \fill[figureInk] (0,1.22) circle (1.15pt);
  \fill[figureInk] (-1.22,0) circle (1.15pt);
  \fill[figureInk] (0,-1.22) circle (1.15pt);
  \fill[figureInk] (0,0) circle (1.15pt);
  \node[bead] at (0.488,0) {$1$};
  \node[bead] at (0.878,0) {$2$};
  \node[bead] at (0,0.488) {$3$};
  \node[bead] at (0,0.878) {$4$};
  \node[bead] at (-0.488,0) {$5$};
  \node[bead] at (-0.878,0) {$6$};
  \node[bead] at (0,-0.488) {$7$};
  \node[bead] at (0,-0.878) {$8$};
  \node[font=\footnotesize] at (0,-1.58) {Source $S$};
\end{scope}
\draw[tarr] (1.46,0)--(3.92,0) node[midway,above=2pt,font=\footnotesize]{Shift ($h=2$)};
\begin{scope}[shift={(5.38,0)}]
  \draw[fgrid] (0,0) circle (1.22);
  \draw[faxis] (-1.35,0)--(1.35,0);
  \draw[faxis] (0,-1.35)--(0,1.35);
  \draw[ray] (0,0)--(1.22,0);
  \draw[ray] (0,0)--(0,1.22);
  \draw[ray] (0,0)--(-1.22,0);
  \draw[ray] (0,0)--(0,-1.22);
  \fill[figureInk] (1.22,0) circle (1.15pt);
  \fill[figureInk] (0,1.22) circle (1.15pt);
  \draw[orig] (-1.22,0) circle (3.6pt);
  \draw[orig] (-1.22,0) circle (5.5pt);
  \fill[figureInk] (-1.22,0) circle (1.15pt);
  \fill[figureInk] (0,-1.22) circle (1.15pt);
  \fill[figureInk] (0,0) circle (1.15pt);
  \node[bead] at (0.488,0) {$1$};
  \node[bead] at (0.878,0) {$2$};
  \node[bead] at (0,0.488) {$3$};
  \node[bead] at (0,0.878) {$4$};
  \node[bead] at (-0.488,0) {$5$};
  \node[bead] at (-0.878,0) {$6$};
  \node[bead] at (0,-0.488) {$7$};
  \node[bead] at (0,-0.878) {$8$};
  \node[font=\footnotesize] at (0,-1.58) {After shift ($h=2$)};
\end{scope}
\draw[tarr] (6.84,0)--(9.3,0) node[midway,above=2pt,font=\footnotesize]{Star subdiv. ($\times 2$)};
\begin{scope}[shift={(10.76,0)}]
  \draw[fgrid] (0,0) circle (1.22);
  \draw[faxis] (-1.35,0)--(1.35,0);
  \draw[faxis] (0,-1.35)--(0,1.35);
  \draw[cray] (0,0)--(0.863,0.863);
  \draw[cray] (0,0)--(-0.863,-0.863);
  \draw[ray] (0,0)--(1.22,0);
  \draw[ray] (0,0)--(0,1.22);
  \draw[ray] (0,0)--(-1.22,0);
  \draw[ray] (0,0)--(0,-1.22);
  \node[bdia] at (1.22,0) {};
  \fill[black!45] (0.863,0.863) circle (1.15pt);
  \node[bdia] at (0,1.22) {};
  \fill[figureInk] (-1.22,0) circle (1.15pt);
  \node[bdia] at (-0.863,-0.863) {};
  \fill[figureInk] (0,-1.22) circle (1.15pt);
  \fill[figureInk] (0,0) circle (1.15pt);
  \node[bead] at (0.488,0) {$1$};
  \node[bead] at (0.878,0) {$2$};
  \node[bead] at (0,0.488) {$3$};
  \node[bead] at (0,0.878) {$4$};
  \node[bead] at (-0.488,0) {$5$};
  \node[bead] at (-0.878,0) {$6$};
  \node[bead] at (0,-0.488) {$7$};
  \node[bead] at (0,-0.878) {$8$};
  \node[font=\footnotesize] at (0,-1.58) {$\PP^2,\ (20,27)$};
\end{scope}
\draw[tarr] (-2.71,-3.4)--(-1.46,-3.4) node[midway,above=2pt,font=\footnotesize]{$\PP^2\to\FF_{1}$};
\begin{scope}[shift={(0,-3.4)}]
  \draw[fgrid] (0,0) circle (1.22);
  \draw[faxis] (-1.35,0)--(1.35,0);
  \draw[faxis] (0,-1.35)--(0,1.35);
  \draw[cray] (0,0)--(0.863,0.863);
  \draw[cray] (0,0)--(-0.863,-0.863);
  \draw[ray] (0,0)--(1.22,0);
  \draw[ray] (0,0)--(0,1.22);
  \draw[ray] (0,0)--(-1.22,0);
  \draw[ray] (0,0)--(0,-1.22);
  \node[bdia] at (1.22,0) {};
  \fill[black!45] (0.863,0.863) circle (1.15pt);
  \node[bdia] at (0,1.22) {};
  \node[bdia] at (-1.22,0) {};
  \node[bdia] at (-0.863,-0.863) {};
  \fill[figureInk] (0,-1.22) circle (1.15pt);
  \fill[figureInk] (0,0) circle (1.15pt);
  \node[bead] at (0.488,0) {$1$};
  \node[bead] at (0.878,0) {$2$};
  \node[bead] at (0,0.488) {$3$};
  \node[bead] at (0,0.878) {$4$};
  \node[bead] at (-0.488,0) {$5$};
  \node[bead] at (-0.878,0) {$6$};
  \node[bead] at (0,-0.488) {$7$};
  \node[bead] at (0,-0.878) {$8$};
  \node[font=\footnotesize] at (0,-1.58) {$\FF_{1},\ (9,20)$};
\end{scope}
\draw[tarr] (1.46,-3.4)--(3.92,-3.4) node[midway,above=2pt,font=\footnotesize]{$\FF_{1}\to\FF_{0}$};
\begin{scope}[shift={(5.38,-3.4)}]
  \draw[fgrid] (0,0) circle (1.22);
  \draw[faxis] (-1.35,0)--(1.35,0);
  \draw[faxis] (0,-1.35)--(0,1.35);
  \draw[cray] (0,0)--(-0.863,-0.863);
  \draw[cray] (0,0)--(0.863,0.863);
  \draw[ray] (0,0)--(-1.22,0);
  \draw[ray] (0,0)--(0,-1.22);
  \draw[ray] (0,0)--(1.22,0);
  \draw[ray] (0,0)--(0,1.22);
  \node[bdia] at (-1.22,0) {};
  \fill[black!45] (-0.863,-0.863) circle (1.15pt);
  \node[bdia] at (0,-1.22) {};
  \node[bdia] at (1.22,0) {};
  \fill[black!45] (0.863,0.863) circle (1.15pt);
  \node[bdia] at (0,1.22) {};
  \fill[figureInk] (0,0) circle (1.15pt);
  \node[bead] at (-0.488,0) {$5$};
  \node[bead] at (-0.878,0) {$6$};
  \node[bead] at (0,-0.488) {$7$};
  \node[bead] at (0,-0.878) {$8$};
  \node[beadact] at (0.488,0) {$1$};
  \node[beadact] at (0.878,0) {$2$};
  \node[bead] at (0,0.488) {$3$};
  \node[bead] at (0,0.878) {$4$};
  \node[font=\footnotesize] at (0,-1.58) {$\FF_{0},\ (9,17)$};
\end{scope}
\draw[tarr] (6.84,-3.4)--(9.3,-3.4) node[midway,above=2pt,font=\footnotesize]{Mutate $1,2$};
\begin{scope}[shift={(10.76,-3.4)}]
  \draw[fgrid] (0,0) circle (1.22);
  \draw[faxis] (-1.35,0)--(1.35,0);
  \draw[faxis] (0,-1.35)--(0,1.35);
  \draw[cray] (0,0)--(0.863,-0.863);
  \draw[cray] (0,0)--(0.863,0.863);
  \draw[ray] (0,0)--(-1.22,0);
  \draw[ray] (0,0)--(1.091,-0.546);
  \draw[ray] (0,0)--(1.22,0);
  \draw[ray] (0,0)--(0,1.22);
  \node[bdia] at (-1.22,0) {};
  \fill[black!45] (0.863,-0.863) circle (1.15pt);
  \node[bdia] at (1.091,-0.546) {};
  \node[bdia] at (1.22,0) {};
  \fill[black!45] (0.863,0.863) circle (1.15pt);
  \node[bdia] at (0,1.22) {};
  \fill[figureInk] (0,0) circle (1.15pt);
  \node[bead] at (-0.281,0) {$1$};
  \node[bead] at (-0.549,0) {$2$};
  \node[beadact] at (-0.817,0) {$5$};
  \node[beadact] at (-1.086,0) {$6$};
  \node[bead] at (0.436,-0.218) {$7$};
  \node[bead] at (0.786,-0.393) {$8$};
  \node[bead] at (0,0.488) {$3$};
  \node[bead] at (0,0.878) {$4$};
  \node[font=\footnotesize] at (0,-1.58) {$\FF_{2},\ (9,11)$};
\end{scope}
\draw[tarr] (-2.71,-6.8)--(-1.46,-6.8) node[midway,above=2pt,font=\footnotesize]{Mutate $5,6$};
\begin{scope}[shift={(0,-6.8)}]
  \draw[fgrid] (0,0) circle (1.22);
  \draw[faxis] (-1.35,0)--(1.35,0);
  \draw[faxis] (0,-1.35)--(0,1.35);
  \draw[cray] (0,0)--(0.863,-0.863);
  \draw[cray] (0,0)--(-0.863,0.863);
  \draw[ray] (0,0)--(-1.22,0);
  \draw[ray] (0,0)--(1.091,-0.546);
  \draw[ray] (0,0)--(1.22,0);
  \draw[ray] (0,0)--(-1.091,0.546);
  \node[bdia] at (-1.22,0) {};
  \fill[black!45] (0.863,-0.863) circle (1.15pt);
  \node[bdia] at (1.091,-0.546) {};
  \node[bdia] at (1.22,0) {};
  \fill[black!45] (-0.863,0.863) circle (1.15pt);
  \node[bdia] at (-1.091,0.546) {};
  \fill[figureInk] (0,0) circle (1.15pt);
  \node[bead] at (-0.403,0) {$1$};
  \node[bead] at (-0.756,0) {$2$};
  \node[bead] at (0.633,-0.316) {$7$};
  \node[bead] at (0.928,-0.464) {$8$};
  \node[bead] at (0.403,0) {$5$};
  \node[bead] at (0.756,0) {$6$};
  \node[bead] at (-0.633,0.316) {$3$};
  \node[bead] at (-0.928,0.464) {$4$};
  \node[font=\footnotesize] at (0,-1.58) {$\FF_{0},\ (9,5)$};
\end{scope}
\draw[tarr] (1.46,-6.8)--(3.92,-6.8) node[midway,above=2pt,font=\footnotesize]{$\FF_{0}\to\FF_{0}$};
\begin{scope}[shift={(5.38,-6.8)}]
  \draw[fgrid] (0,0) circle (1.22);
  \draw[faxis] (-1.35,0)--(1.35,0);
  \draw[faxis] (0,-1.35)--(0,1.35);
  \draw[cray] (0,0)--(0.863,-0.863);
  \draw[cray] (0,0)--(-0.863,0.863);
  \draw[ray] (0,0)--(-1.22,0);
  \draw[ray] (0,0)--(1.091,-0.546);
  \draw[ray] (0,0)--(1.22,0);
  \draw[ray] (0,0)--(-1.091,0.546);
  \node[bdia] at (-1.22,0) {};
  \fill[black!45] (0.863,-0.863) circle (1.15pt);
  \node[bdia] at (1.091,-0.546) {};
  \node[bdia] at (1.22,0) {};
  \fill[black!45] (-0.863,0.863) circle (1.15pt);
  \node[bdia] at (-1.091,0.546) {};
  \fill[figureInk] (0,0) circle (1.15pt);
  \node[bead] at (-0.403,0) {$1$};
  \node[bead] at (-0.756,0) {$2$};
  \node[bead] at (0.633,-0.316) {$7$};
  \node[bead] at (0.928,-0.464) {$8$};
  \node[bead] at (0.403,0) {$5$};
  \node[bead] at (0.756,0) {$6$};
  \node[bead] at (-0.633,0.316) {$3$};
  \node[bead] at (-0.928,0.464) {$4$};
  \node[font=\footnotesize] at (0,-1.58) {$\FF_{0},\ (3,5)$};
\end{scope}
\draw[tarr] (6.84,-6.8)--(9.3,-6.8) node[midway,above=2pt,font=\footnotesize]{$\FF_{0}\to\FF_{1}$};
\begin{scope}[shift={(10.76,-6.8)}]
  \draw[fgrid] (0,0) circle (1.22);
  \draw[faxis] (-1.35,0)--(1.35,0);
  \draw[faxis] (0,-1.35)--(0,1.35);
  \draw[cray] (0,0)--(0.863,-0.863);
  \draw[cray] (0,0)--(-0.863,0.863);
  \draw[ray] (0,0)--(-1.091,0.546);
  \draw[ray] (0,0)--(-1.22,0);
  \draw[ray] (0,0)--(1.091,-0.546);
  \draw[ray] (0,0)--(1.22,0);
  \node[bdia] at (-1.091,0.546) {};
  \node[bdia] at (-1.22,0) {};
  \fill[black!45] (0.863,-0.863) circle (1.15pt);
  \node[bdia] at (1.091,-0.546) {};
  \fill[figureInk] (1.22,0) circle (1.15pt);
  \node[bdia] at (-0.863,0.863) {};
  \fill[figureInk] (0,0) circle (1.15pt);
  \node[bead] at (-0.633,0.316) {$3$};
  \node[bead] at (-0.928,0.464) {$4$};
  \node[bead] at (-0.403,0) {$1$};
  \node[bead] at (-0.756,0) {$2$};
  \node[bead] at (0.633,-0.316) {$7$};
  \node[bead] at (0.928,-0.464) {$8$};
  \node[bead] at (0.403,0) {$5$};
  \node[bead] at (0.756,0) {$6$};
  \node[font=\footnotesize] at (0,-1.58) {$\FF_{1},\ (3,4)$};
\end{scope}
\draw[tarr] (-2.71,-10.2)--(-1.46,-10.2) node[midway,above=2pt,font=\footnotesize]{$\mathrm{SL}_2(\Z)$};
\begin{scope}[shift={(0,-10.2)}]
  \draw[fgrid] (0,0) circle (1.22);
  \draw[faxis] (-1.35,0)--(1.35,0);
  \draw[faxis] (0,-1.35)--(0,1.35);
  \draw[cray] (0,0)--(-0.863,0.863);
  \draw[cray] (0,0)--(0.863,-0.863);
  \draw[ray] (0,0)--(1.22,0);
  \draw[ray] (0,0)--(0,1.22);
  \draw[ray] (0,0)--(-1.22,0);
  \draw[ray] (0,0)--(0,-1.22);
  \node[bdia] at (1.22,0) {};
  \node[bdia] at (0,1.22) {};
  \fill[black!45] (-0.863,0.863) circle (1.15pt);
  \node[bdia] at (-1.22,0) {};
  \fill[figureInk] (0,-1.22) circle (1.15pt);
  \node[bdia] at (0.863,-0.863) {};
  \fill[figureInk] (0,0) circle (1.15pt);
  \node[beadact] at (0.488,0) {$3$};
  \node[beadact] at (0.878,0) {$4$};
  \node[bead] at (0,0.488) {$1$};
  \node[bead] at (0,0.878) {$2$};
  \node[bead] at (-0.488,0) {$7$};
  \node[bead] at (-0.878,0) {$8$};
  \node[bead] at (0,-0.488) {$5$};
  \node[bead] at (0,-0.878) {$6$};
  \node[font=\footnotesize] at (0,-1.58) {$\FF_{1},\ (3,4)$};
\end{scope}
\draw[tarr] (1.46,-10.2)--(3.92,-10.2) node[midway,above=2pt,font=\footnotesize]{Mutate $3,4$};
\begin{scope}[shift={(5.38,-10.2)}]
  \draw[fgrid] (0,0) circle (1.22);
  \draw[faxis] (-1.35,0)--(1.35,0);
  \draw[faxis] (0,-1.35)--(0,1.35);
  \draw[cray] (0,0)--(-0.863,0.863);
  \draw[cray] (0,0)--(1.157,-0.386);
  \draw[ray] (0,0)--(1.22,0);
  \draw[ray] (0,0)--(0,1.22);
  \draw[ray] (0,0)--(-1.22,0);
  \draw[ray] (0,0)--(1.091,-0.546);
  \node[bdia] at (1.22,0) {};
  \node[bdia] at (0,1.22) {};
  \fill[black!45] (-0.863,0.863) circle (1.15pt);
  \node[bdia] at (-1.22,0) {};
  \fill[figureInk] (1.091,-0.546) circle (1.15pt);
  \node[bdia] at (1.157,-0.386) {};
  \fill[figureInk] (0,0) circle (1.15pt);
  \node[bead] at (0,0.488) {$1$};
  \node[bead] at (0,0.878) {$2$};
  \node[bead] at (-0.281,0) {$3$};
  \node[bead] at (-0.549,0) {$4$};
  \node[beadact] at (-0.817,0) {$7$};
  \node[beadact] at (-1.086,0) {$8$};
  \node[bead] at (0.436,-0.218) {$5$};
  \node[bead] at (0.786,-0.393) {$6$};
  \node[font=\footnotesize] at (0,-1.58) {$\FF_{3},\ (3,2)$};
\end{scope}
\draw[tarr] (6.84,-10.2)--(9.3,-10.2) node[midway,above=2pt,font=\footnotesize]{Mutate $7,8$};
\begin{scope}[shift={(10.76,-10.2)}]
  \draw[fgrid] (0,0) circle (1.22);
  \draw[faxis] (-1.35,0)--(1.35,0);
  \draw[faxis] (0,-1.35)--(0,1.35);
  \draw[cray] (0,0)--(-1.157,0.386);
  \draw[cray] (0,0)--(1.157,-0.386);
  \draw[ray] (0,0)--(1.22,0);
  \draw[ray] (0,0)--(-1.091,0.546);
  \draw[ray] (0,0)--(-1.22,0);
  \draw[ray] (0,0)--(1.091,-0.546);
  \node[bdia] at (1.22,0) {};
  \node[bdia] at (-1.091,0.546) {};
  \fill[black!45] (-1.157,0.386) circle (1.15pt);
  \node[bdia] at (-1.22,0) {};
  \fill[figureInk] (1.091,-0.546) circle (1.15pt);
  \node[bdia] at (1.157,-0.386) {};
  \fill[figureInk] (0,0) circle (1.15pt);
  \node[bead] at (0.403,0) {$7$};
  \node[bead] at (0.756,0) {$8$};
  \node[bead] at (-0.633,0.316) {$1$};
  \node[bead] at (-0.928,0.464) {$2$};
  \node[bead] at (-0.403,0) {$3$};
  \node[bead] at (-0.756,0) {$4$};
  \node[bead] at (0.633,-0.316) {$5$};
  \node[bead] at (0.928,-0.464) {$6$};
  \node[font=\footnotesize] at (0,-1.58) {$\FF_{1},\ (3,0)$};
\end{scope}
\draw[tarr] (-2.71,-13.6)--(-1.46,-13.6) node[midway,above=2pt,font=\footnotesize]{$\FF_{1}\to\PP^2$};
\begin{scope}[shift={(0,-13.6)}]
  \draw[fgrid] (0,0) circle (1.22);
  \draw[faxis] (-1.35,0)--(1.35,0);
  \draw[faxis] (0,-1.35)--(0,1.35);
  \draw[cray] (0,0)--(1.157,-0.386);
  \draw[cray] (0,0)--(-1.157,0.386);
  \draw[ray] (0,0)--(-1.22,0);
  \draw[ray] (0,0)--(1.091,-0.546);
  \draw[ray] (0,0)--(1.22,0);
  \draw[ray] (0,0)--(-1.091,0.546);
  \node[bdia] at (-1.22,0) {};
  \fill[figureInk] (1.091,-0.546) circle (1.15pt);
  \node[bdia] at (1.157,-0.386) {};
  \fill[figureInk] (1.22,0) circle (1.15pt);
  \node[bdia] at (-1.091,0.546) {};
  \fill[black!45] (-1.157,0.386) circle (1.15pt);
  \fill[figureInk] (0,0) circle (1.15pt);
  \node[bead] at (-0.403,0) {$3$};
  \node[bead] at (-0.756,0) {$4$};
  \node[bead] at (0.633,-0.316) {$5$};
  \node[bead] at (0.928,-0.464) {$6$};
  \node[bead] at (0.403,0) {$7$};
  \node[bead] at (0.756,0) {$8$};
  \node[bead] at (-0.633,0.316) {$1$};
  \node[bead] at (-0.928,0.464) {$2$};
  \node[font=\footnotesize] at (0,-1.58) {$\PP^2,\ (2,0)$};
\end{scope}
\draw[tarr] (1.46,-13.6)--(3.92,-13.6) node[midway,above=2pt,font=\footnotesize]{$\mathrm{SL}_2(\Z)$};
\begin{scope}[shift={(5.38,-13.6)}]
  \draw[fgrid] (0,0) circle (1.22);
  \draw[faxis] (-1.35,0)--(1.35,0);
  \draw[faxis] (0,-1.35)--(0,1.35);
  \draw[cray] (0,0)--(0.863,0.863);
  \draw[cray] (0,0)--(-0.863,-0.863);
  \draw[ray] (0,0)--(1.22,0);
  \draw[ray] (0,0)--(0,1.22);
  \draw[ray] (0,0)--(-1.22,0);
  \draw[ray] (0,0)--(0,-1.22);
  \node[bdia] at (1.22,0) {};
  \fill[black!45] (0.863,0.863) circle (1.15pt);
  \node[bdia] at (0,1.22) {};
  \fill[figureInk] (-1.22,0) circle (1.15pt);
  \node[bdia] at (-0.863,-0.863) {};
  \fill[figureInk] (0,-1.22) circle (1.15pt);
  \fill[figureInk] (0,0) circle (1.15pt);
  \node[bead] at (0.488,0) {$1$};
  \node[bead] at (0.878,0) {$2$};
  \node[bead] at (0,0.488) {$3$};
  \node[bead] at (0,0.878) {$4$};
  \node[bead] at (-0.488,0) {$5$};
  \node[bead] at (-0.878,0) {$6$};
  \node[bead] at (0,-0.488) {$7$};
  \node[bead] at (0,-0.878) {$8$};
  \node[font=\footnotesize] at (0,-1.58) {$\PP^2,\ (2,0)$};
\end{scope}
\draw[tarr] (6.84,-13.6)--(9.3,-13.6) node[midway,above=2pt,font=\footnotesize,align=center]{Relabel\\$(1\,2)(3\,4)$\\$(5\,6)(7\,8)$};
\begin{scope}[shift={(10.76,-13.6)}]
  \draw[fgrid] (0,0) circle (1.22);
  \draw[faxis] (-1.35,0)--(1.35,0);
  \draw[faxis] (0,-1.35)--(0,1.35);
  \draw[cray] (0,0)--(0.863,0.863);
  \draw[cray] (0,0)--(-0.863,-0.863);
  \draw[ray] (0,0)--(1.22,0);
  \draw[ray] (0,0)--(0,1.22);
  \draw[ray] (0,0)--(-1.22,0);
  \draw[ray] (0,0)--(0,-1.22);
  \node[bdia] at (1.22,0) {};
  \fill[black!45] (0.863,0.863) circle (1.15pt);
  \node[bdia] at (0,1.22) {};
  \fill[figureInk] (-1.22,0) circle (1.15pt);
  \node[bdia] at (-0.863,-0.863) {};
  \fill[figureInk] (0,-1.22) circle (1.15pt);
  \fill[figureInk] (0,0) circle (1.15pt);
  \node[bead] at (0.488,0) {$1$};
  \node[bead] at (0.878,0) {$2$};
  \node[bead] at (0,0.488) {$3$};
  \node[bead] at (0,0.878) {$4$};
  \node[bead] at (-0.488,0) {$5$};
  \node[bead] at (-0.878,0) {$6$};
  \node[bead] at (0,-0.488) {$7$};
  \node[bead] at (0,-0.878) {$8$};
  \node[font=\footnotesize] at (0,-1.58) {$\PP^2,\ (2,0)$};
\end{scope}
\draw[tarr] (-2.71,-17)--(-1.46,-17) node[midway,above=2pt,font=\footnotesize,align=center]{Undo subdivision\\($\times 2$)};
\begin{scope}[shift={(0,-17)}]
  \draw[fgrid] (0,0) circle (1.22);
  \draw[faxis] (-1.35,0)--(1.35,0);
  \draw[faxis] (0,-1.35)--(0,1.35);
  \draw[ray] (0,0)--(1.22,0);
  \draw[ray] (0,0)--(0,1.22);
  \draw[ray] (0,0)--(-1.22,0);
  \draw[ray] (0,0)--(0,-1.22);
  \draw[orig] (1.22,0) circle (3.6pt);
  \draw[orig] (1.22,0) circle (5.5pt);
  \fill[figureInk] (1.22,0) circle (1.15pt);
  \fill[figureInk] (0,1.22) circle (1.15pt);
  \fill[figureInk] (-1.22,0) circle (1.15pt);
  \fill[figureInk] (0,-1.22) circle (1.15pt);
  \fill[figureInk] (0,0) circle (1.15pt);
  \node[bead] at (0.488,0) {$1$};
  \node[bead] at (0.878,0) {$2$};
  \node[bead] at (0,0.488) {$3$};
  \node[bead] at (0,0.878) {$4$};
  \node[bead] at (-0.488,0) {$5$};
  \node[bead] at (-0.878,0) {$6$};
  \node[bead] at (0,-0.488) {$7$};
  \node[bead] at (0,-0.878) {$8$};
  \node[font=\footnotesize] at (0,-1.58) {Original presentation $S$};
\end{scope}
\end{tikzpicture}
\caption{The algorithm of Section~\ref{sec:algorithm} applied to the $q$-$\mathrm{P}_{\mathrm{VI}}$ time evolution in Example~\ref{ex:qp6-algo} (each run of star subdivisions, mutations on the same ray, or inverse star subdivisions is grouped into one arrow).
Read rows left to right, then continue at the left of the next row. Rays are normalized to the unit circle, with solid lines for components surviving contraction, dashed lines for temporary star subdivisions from Lemma~\ref{lem:reduction} (contracted components), the double circle ({\captioncirclefont ◎}) for the boundary starting point, and diamonds ($\diamond$) for rays of the current reference surface ($\PP^2$ or $\FF_k$).
Circled numbers label interior points (colored circles mark the next mutations), and each descent stage shows its reference surface and pair $(W,M)$ (equation \eqref{eq:order}) below. The arrows $\PP^2\to\FF_1,\ \FF_1\to\PP^2,\ \FF_1\to\FF_0,\ \FF_0\to\FF_1$ change the reference fan ($\diamond$) and corner subdivision order with the fan fixed, and $\FF_0\to\FF_0$ exchanges the two factors of $\PP^1\times\PP^1$.}
\label{fig:qp6-algo}
\end{figure}
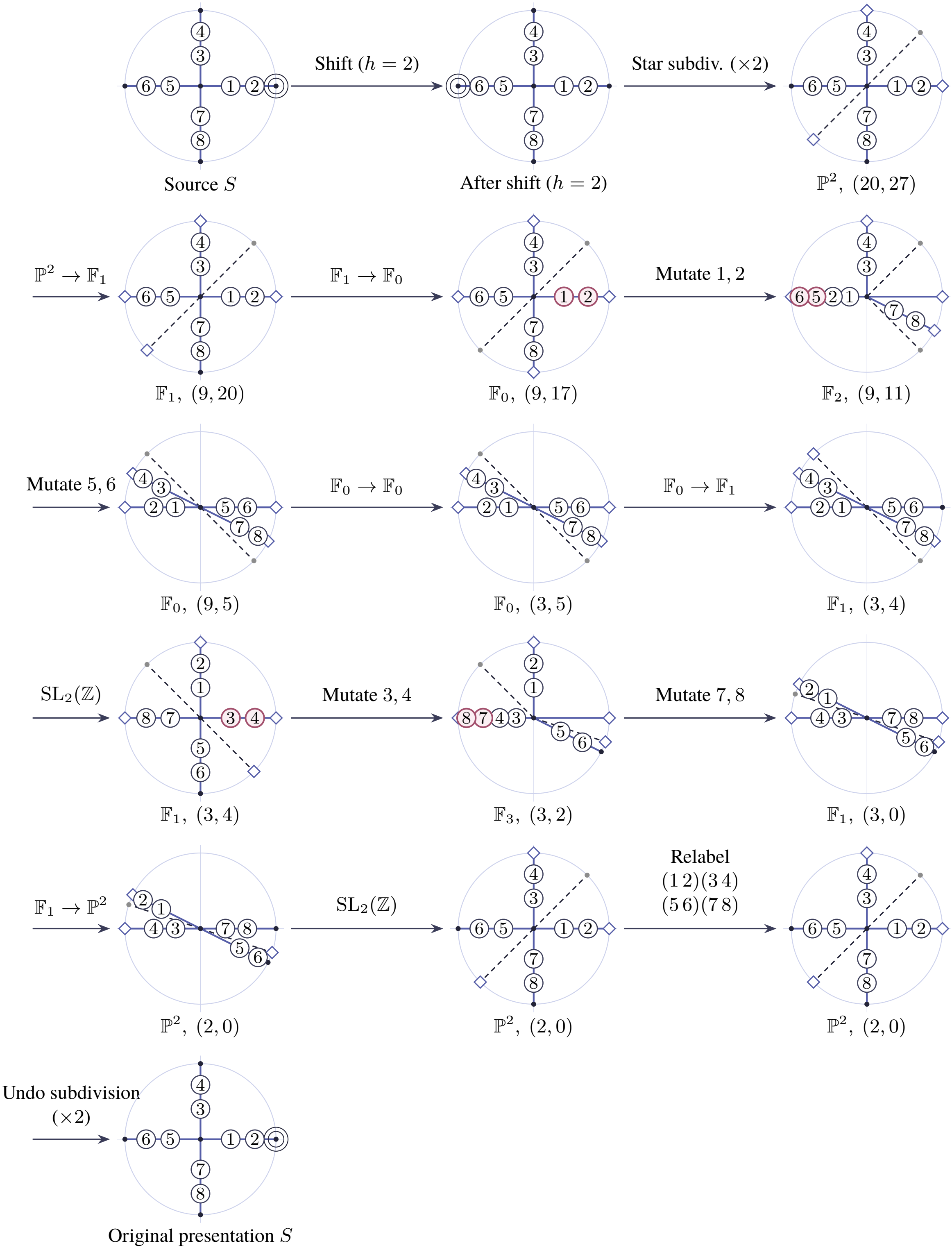

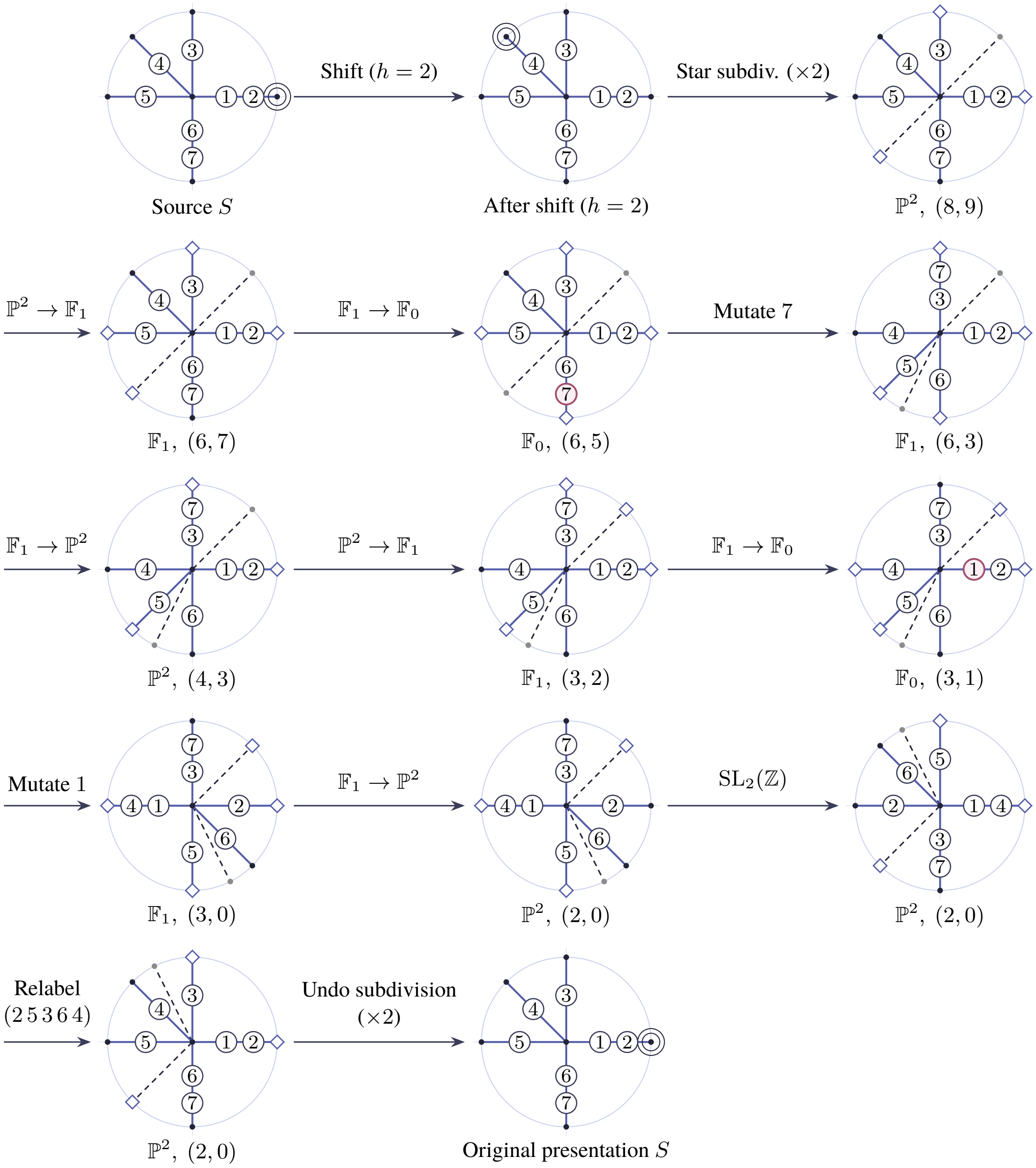
\begin{figure}
\centering
\begin{tikzpicture}[fan diagram]
\begin{scope}[shift={(0,0)}]
  \draw[fgrid] (0,0) circle (1.22);
  \draw[faxis] (-1.35,0)--(1.35,0);
  \draw[faxis] (0,-1.35)--(0,1.35);
  \draw[ray] (0,0)--(1.22,0);
  \draw[ray] (0,0)--(0,1.22);
  \draw[ray] (0,0)--(-0.863,0.863);
  \draw[ray] (0,0)--(-1.22,0);
  \draw[ray] (0,0)--(0,-1.22);
  \draw[orig] (1.22,0) circle (3.6pt);
  \draw[orig] (1.22,0) circle (5.5pt);
  \fill[figureInk] (1.22,0) circle (1.15pt);
  \fill[figureInk] (0,1.22) circle (1.15pt);
  \fill[figureInk] (-0.863,0.863) circle (1.15pt);
  \fill[figureInk] (-1.22,0) circle (1.15pt);
  \fill[figureInk] (0,-1.22) circle (1.15pt);
  \fill[figureInk] (0,0) circle (1.15pt);
  \node[bead] at (0.488,0) {$1$};
  \node[bead] at (0.878,0) {$2$};
  \node[bead] at (0,0.671) {$3$};
  \node[bead] at (-0.474,0.474) {$4$};
  \node[bead] at (-0.671,0) {$5$};
  \node[bead] at (0,-0.488) {$6$};
  \node[bead] at (0,-0.878) {$7$};
  \node[font=\footnotesize] at (0,-1.58) {Source $S$};
\end{scope}
\draw[tarr] (1.46,0)--(3.92,0) node[midway,above=2pt,font=\footnotesize]{Shift ($h=2$)};
\begin{scope}[shift={(5.38,0)}]
  \draw[fgrid] (0,0) circle (1.22);
  \draw[faxis] (-1.35,0)--(1.35,0);
  \draw[faxis] (0,-1.35)--(0,1.35);
  \draw[ray] (0,0)--(1.22,0);
  \draw[ray] (0,0)--(0,1.22);
  \draw[ray] (0,0)--(-0.863,0.863);
  \draw[ray] (0,0)--(-1.22,0);
  \draw[ray] (0,0)--(0,-1.22);
  \fill[figureInk] (1.22,0) circle (1.15pt);
  \fill[figureInk] (0,1.22) circle (1.15pt);
  \draw[orig] (-0.863,0.863) circle (3.6pt);
  \draw[orig] (-0.863,0.863) circle (5.5pt);
  \fill[figureInk] (-0.863,0.863) circle (1.15pt);
  \fill[figureInk] (-1.22,0) circle (1.15pt);
  \fill[figureInk] (0,-1.22) circle (1.15pt);
  \fill[figureInk] (0,0) circle (1.15pt);
  \node[bead] at (0.488,0) {$1$};
  \node[bead] at (0.878,0) {$2$};
  \node[bead] at (0,0.671) {$3$};
  \node[bead] at (-0.474,0.474) {$4$};
  \node[bead] at (-0.671,0) {$5$};
  \node[bead] at (0,-0.488) {$6$};
  \node[bead] at (0,-0.878) {$7$};
  \node[font=\footnotesize] at (0,-1.58) {After shift ($h=2$)};
\end{scope}
\draw[tarr] (6.84,0)--(9.3,0) node[midway,above=2pt,font=\footnotesize]{Star subdiv. ($\times 2$)};
\begin{scope}[shift={(10.76,0)}]
  \draw[fgrid] (0,0) circle (1.22);
  \draw[faxis] (-1.35,0)--(1.35,0);
  \draw[faxis] (0,-1.35)--(0,1.35);
  \draw[cray] (0,0)--(0.863,0.863);
  \draw[cray] (0,0)--(-0.863,-0.863);
  \draw[ray] (0,0)--(1.22,0);
  \draw[ray] (0,0)--(0,1.22);
  \draw[ray] (0,0)--(-0.863,0.863);
  \draw[ray] (0,0)--(-1.22,0);
  \draw[ray] (0,0)--(0,-1.22);
  \node[bdia] at (1.22,0) {};
  \fill[black!45] (0.863,0.863) circle (1.15pt);
  \node[bdia] at (0,1.22) {};
  \fill[figureInk] (-0.863,0.863) circle (1.15pt);
  \fill[figureInk] (-1.22,0) circle (1.15pt);
  \node[bdia] at (-0.863,-0.863) {};
  \fill[figureInk] (0,-1.22) circle (1.15pt);
  \fill[figureInk] (0,0) circle (1.15pt);
  \node[bead] at (0.488,0) {$1$};
  \node[bead] at (0.878,0) {$2$};
  \node[bead] at (0,0.671) {$3$};
  \node[bead] at (-0.474,0.474) {$4$};
  \node[bead] at (-0.671,0) {$5$};
  \node[bead] at (0,-0.488) {$6$};
  \node[bead] at (0,-0.878) {$7$};
  \node[font=\footnotesize] at (0,-1.58) {$\PP^2,\ (8,9)$};
\end{scope}
\draw[tarr] (-2.71,-3.4)--(-1.46,-3.4) node[midway,above=2pt,font=\footnotesize]{$\PP^2\to\FF_{1}$};
\begin{scope}[shift={(0,-3.4)}]
  \draw[fgrid] (0,0) circle (1.22);
  \draw[faxis] (-1.35,0)--(1.35,0);
  \draw[faxis] (0,-1.35)--(0,1.35);
  \draw[cray] (0,0)--(0.863,0.863);
  \draw[cray] (0,0)--(-0.863,-0.863);
  \draw[ray] (0,0)--(1.22,0);
  \draw[ray] (0,0)--(0,1.22);
  \draw[ray] (0,0)--(-0.863,0.863);
  \draw[ray] (0,0)--(-1.22,0);
  \draw[ray] (0,0)--(0,-1.22);
  \node[bdia] at (1.22,0) {};
  \fill[black!45] (0.863,0.863) circle (1.15pt);
  \node[bdia] at (0,1.22) {};
  \fill[figureInk] (-0.863,0.863) circle (1.15pt);
  \node[bdia] at (-1.22,0) {};
  \node[bdia] at (-0.863,-0.863) {};
  \fill[figureInk] (0,-1.22) circle (1.15pt);
  \fill[figureInk] (0,0) circle (1.15pt);
  \node[bead] at (0.488,0) {$1$};
  \node[bead] at (0.878,0) {$2$};
  \node[bead] at (0,0.671) {$3$};
  \node[bead] at (-0.474,0.474) {$4$};
  \node[bead] at (-0.671,0) {$5$};
  \node[bead] at (0,-0.488) {$6$};
  \node[bead] at (0,-0.878) {$7$};
  \node[font=\footnotesize] at (0,-1.58) {$\FF_{1},\ (6,7)$};
\end{scope}
\draw[tarr] (1.46,-3.4)--(3.92,-3.4) node[midway,above=2pt,font=\footnotesize]{$\FF_{1}\to\FF_{0}$};
\begin{scope}[shift={(5.38,-3.4)}]
  \draw[fgrid] (0,0) circle (1.22);
  \draw[faxis] (-1.35,0)--(1.35,0);
  \draw[faxis] (0,-1.35)--(0,1.35);
  \draw[cray] (0,0)--(-0.863,-0.863);
  \draw[cray] (0,0)--(0.863,0.863);
  \draw[ray] (0,0)--(-1.22,0);
  \draw[ray] (0,0)--(0,-1.22);
  \draw[ray] (0,0)--(1.22,0);
  \draw[ray] (0,0)--(0,1.22);
  \draw[ray] (0,0)--(-0.863,0.863);
  \node[bdia] at (-1.22,0) {};
  \fill[black!45] (-0.863,-0.863) circle (1.15pt);
  \node[bdia] at (0,-1.22) {};
  \node[bdia] at (1.22,0) {};
  \fill[black!45] (0.863,0.863) circle (1.15pt);
  \node[bdia] at (0,1.22) {};
  \fill[figureInk] (-0.863,0.863) circle (1.15pt);
  \fill[figureInk] (0,0) circle (1.15pt);
  \node[bead] at (-0.671,0) {$5$};
  \node[bead] at (0,-0.488) {$6$};
  \node[beadact] at (0,-0.878) {$7$};
  \node[bead] at (0.488,0) {$1$};
  \node[bead] at (0.878,0) {$2$};
  \node[bead] at (0,0.671) {$3$};
  \node[bead] at (-0.474,0.474) {$4$};
  \node[font=\footnotesize] at (0,-1.58) {$\FF_{0},\ (6,5)$};
\end{scope}
\draw[tarr] (6.84,-3.4)--(9.3,-3.4) node[midway,above=2pt,font=\footnotesize]{Mutate $7$};
\begin{scope}[shift={(10.76,-3.4)}]
  \draw[fgrid] (0,0) circle (1.22);
  \draw[faxis] (-1.35,0)--(1.35,0);
  \draw[faxis] (0,-1.35)--(0,1.35);
  \draw[cray] (0,0)--(-0.546,-1.091);
  \draw[cray] (0,0)--(0.863,0.863);
  \draw[ray] (0,0)--(0,1.22);
  \draw[ray] (0,0)--(-1.22,0);
  \draw[ray] (0,0)--(-0.863,-0.863);
  \draw[ray] (0,0)--(0,-1.22);
  \draw[ray] (0,0)--(1.22,0);
  \node[bdia] at (0,1.22) {};
  \fill[figureInk] (-1.22,0) circle (1.15pt);
  \node[bdia] at (-0.863,-0.863) {};
  \fill[black!45] (-0.546,-1.091) circle (1.15pt);
  \node[bdia] at (0,-1.22) {};
  \node[bdia] at (1.22,0) {};
  \fill[black!45] (0.863,0.863) circle (1.15pt);
  \fill[figureInk] (0,0) circle (1.15pt);
  \node[bead] at (0,0.488) {$3$};
  \node[bead] at (0,0.878) {$7$};
  \node[bead] at (-0.671,0) {$4$};
  \node[bead] at (-0.474,-0.474) {$5$};
  \node[bead] at (0,-0.671) {$6$};
  \node[bead] at (0.488,0) {$1$};
  \node[bead] at (0.878,0) {$2$};
  \node[font=\footnotesize] at (0,-1.58) {$\FF_1,\ (6,3)$};
\end{scope}
\draw[tarr] (-2.71,-6.8)--(-1.46,-6.8) node[midway,above=2pt,font=\footnotesize]{$\FF_1\to\PP^2$};
\begin{scope}[shift={(0,-6.8)}]
  \draw[fgrid] (0,0) circle (1.22);
  \draw[faxis] (-1.35,0)--(1.35,0);
  \draw[faxis] (0,-1.35)--(0,1.35);
  \draw[cray] (0,0)--(-0.546,-1.091);
  \draw[cray] (0,0)--(0.863,0.863);
  \draw[ray] (0,0)--(0,1.22);
  \draw[ray] (0,0)--(-1.22,0);
  \draw[ray] (0,0)--(-0.863,-0.863);
  \draw[ray] (0,0)--(0,-1.22);
  \draw[ray] (0,0)--(1.22,0);
  \node[bdia] at (0,1.22) {};
  \fill[figureInk] (-1.22,0) circle (1.15pt);
  \node[bdia] at (-0.863,-0.863) {};
  \fill[black!45] (-0.546,-1.091) circle (1.15pt);
  \fill[figureInk] (0,-1.22) circle (1.15pt);
  \node[bdia] at (1.22,0) {};
  \fill[black!45] (0.863,0.863) circle (1.15pt);
  \fill[figureInk] (0,0) circle (1.15pt);
  \node[bead] at (0,0.488) {$3$};
  \node[bead] at (0,0.878) {$7$};
  \node[bead] at (-0.671,0) {$4$};
  \node[bead] at (-0.474,-0.474) {$5$};
  \node[bead] at (0,-0.671) {$6$};
  \node[bead] at (0.488,0) {$1$};
  \node[bead] at (0.878,0) {$2$};
  \node[font=\footnotesize] at (0,-1.58) {$\PP^2,\ (4,3)$};
\end{scope}
\draw[tarr] (1.46,-6.8)--(3.92,-6.8) node[midway,above=2pt,font=\footnotesize]{$\PP^2\to\FF_{1}$};
\begin{scope}[shift={(5.38,-6.8)}]
  \draw[fgrid] (0,0) circle (1.22);
  \draw[faxis] (-1.35,0)--(1.35,0);
  \draw[faxis] (0,-1.35)--(0,1.35);
  \draw[cray] (0,0)--(-0.546,-1.091);
  \draw[cray] (0,0)--(0.863,0.863);
  \draw[ray] (0,0)--(0,1.22);
  \draw[ray] (0,0)--(-1.22,0);
  \draw[ray] (0,0)--(-0.863,-0.863);
  \draw[ray] (0,0)--(0,-1.22);
  \draw[ray] (0,0)--(1.22,0);
  \node[bdia] at (0,1.22) {};
  \fill[figureInk] (-1.22,0) circle (1.15pt);
  \node[bdia] at (-0.863,-0.863) {};
  \fill[black!45] (-0.546,-1.091) circle (1.15pt);
  \fill[figureInk] (0,-1.22) circle (1.15pt);
  \node[bdia] at (1.22,0) {};
  \node[bdia] at (0.863,0.863) {};
  \fill[figureInk] (0,0) circle (1.15pt);
  \node[bead] at (0,0.488) {$3$};
  \node[bead] at (0,0.878) {$7$};
  \node[bead] at (-0.671,0) {$4$};
  \node[bead] at (-0.474,-0.474) {$5$};
  \node[bead] at (0,-0.671) {$6$};
  \node[bead] at (0.488,0) {$1$};
  \node[bead] at (0.878,0) {$2$};
  \node[font=\footnotesize] at (0,-1.58) {$\FF_{1},\ (3,2)$};
\end{scope}
\draw[tarr] (6.84,-6.8)--(9.3,-6.8) node[midway,above=2pt,font=\footnotesize]{$\FF_{1}\to\FF_{0}$};
\begin{scope}[shift={(10.76,-6.8)}]
  \draw[fgrid] (0,0) circle (1.22);
  \draw[faxis] (-1.35,0)--(1.35,0);
  \draw[faxis] (0,-1.35)--(0,1.35);
  \draw[cray] (0,0)--(0.863,0.863);
  \draw[cray] (0,0)--(-0.546,-1.091);
  \draw[ray] (0,0)--(0,1.22);
  \draw[ray] (0,0)--(-1.22,0);
  \draw[ray] (0,0)--(-0.863,-0.863);
  \draw[ray] (0,0)--(0,-1.22);
  \draw[ray] (0,0)--(1.22,0);
  \node[bdia] at (0.863,0.863) {};
  \fill[figureInk] (0,1.22) circle (1.15pt);
  \node[bdia] at (-1.22,0) {};
  \node[bdia] at (-0.863,-0.863) {};
  \fill[black!45] (-0.546,-1.091) circle (1.15pt);
  \fill[figureInk] (0,-1.22) circle (1.15pt);
  \node[bdia] at (1.22,0) {};
  \fill[figureInk] (0,0) circle (1.15pt);
  \node[bead] at (0,0.488) {$3$};
  \node[bead] at (0,0.878) {$7$};
  \node[bead] at (-0.671,0) {$4$};
  \node[bead] at (-0.474,-0.474) {$5$};
  \node[bead] at (0,-0.671) {$6$};
  \node[beadact] at (0.488,0) {$1$};
  \node[bead] at (0.878,0) {$2$};
  \node[font=\footnotesize] at (0,-1.58) {$\FF_{0},\ (3,1)$};
\end{scope}
\draw[tarr] (-2.71,-10.2)--(-1.46,-10.2) node[midway,above=2pt,font=\footnotesize]{Mutate $1$};
\begin{scope}[shift={(0,-10.2)}]
  \draw[fgrid] (0,0) circle (1.22);
  \draw[faxis] (-1.35,0)--(1.35,0);
  \draw[faxis] (0,-1.35)--(0,1.35);
  \draw[cray] (0,0)--(0.546,-1.091);
  \draw[cray] (0,0)--(0.863,0.863);
  \draw[ray] (0,0)--(-1.22,0);
  \draw[ray] (0,0)--(0,-1.22);
  \draw[ray] (0,0)--(0.863,-0.863);
  \draw[ray] (0,0)--(1.22,0);
  \draw[ray] (0,0)--(0,1.22);
  \node[bdia] at (-1.22,0) {};
  \node[bdia] at (0,-1.22) {};
  \fill[black!45] (0.546,-1.091) circle (1.15pt);
  \fill[figureInk] (0.863,-0.863) circle (1.15pt);
  \node[bdia] at (1.22,0) {};
  \node[bdia] at (0.863,0.863) {};
  \fill[figureInk] (0,1.22) circle (1.15pt);
  \fill[figureInk] (0,0) circle (1.15pt);
  \node[bead] at (-0.488,0) {$1$};
  \node[bead] at (-0.878,0) {$4$};
  \node[bead] at (0,-0.671) {$5$};
  \node[bead] at (0.474,-0.474) {$6$};
  \node[bead] at (0.671,0) {$2$};
  \node[bead] at (0,0.488) {$3$};
  \node[bead] at (0,0.878) {$7$};
  \node[font=\footnotesize] at (0,-1.58) {$\FF_1,\ (3,0)$};
\end{scope}
\draw[tarr] (1.46,-10.2)--(3.92,-10.2) node[midway,above=2pt,font=\footnotesize]{$\FF_1\to\PP^2$};
\begin{scope}[shift={(5.38,-10.2)}]
  \draw[fgrid] (0,0) circle (1.22);
  \draw[faxis] (-1.35,0)--(1.35,0);
  \draw[faxis] (0,-1.35)--(0,1.35);
  \draw[cray] (0,0)--(0.546,-1.091);
  \draw[cray] (0,0)--(0.863,0.863);
  \draw[ray] (0,0)--(-1.22,0);
  \draw[ray] (0,0)--(0,-1.22);
  \draw[ray] (0,0)--(0.863,-0.863);
  \draw[ray] (0,0)--(1.22,0);
  \draw[ray] (0,0)--(0,1.22);
  \node[bdia] at (-1.22,0) {};
  \node[bdia] at (0,-1.22) {};
  \fill[black!45] (0.546,-1.091) circle (1.15pt);
  \fill[figureInk] (0.863,-0.863) circle (1.15pt);
  \fill[figureInk] (1.22,0) circle (1.15pt);
  \node[bdia] at (0.863,0.863) {};
  \fill[figureInk] (0,1.22) circle (1.15pt);
  \fill[figureInk] (0,0) circle (1.15pt);
  \node[bead] at (-0.488,0) {$1$};
  \node[bead] at (-0.878,0) {$4$};
  \node[bead] at (0,-0.671) {$5$};
  \node[bead] at (0.474,-0.474) {$6$};
  \node[bead] at (0.671,0) {$2$};
  \node[bead] at (0,0.488) {$3$};
  \node[bead] at (0,0.878) {$7$};
  \node[font=\footnotesize] at (0,-1.58) {$\PP^2,\ (2,0)$};
\end{scope}
\draw[tarr] (6.84,-10.2)--(9.3,-10.2) node[midway,above=2pt,font=\footnotesize]{$\mathrm{SL}_2(\Z)$};
\begin{scope}[shift={(10.76,-10.2)}]
  \draw[fgrid] (0,0) circle (1.22);
  \draw[faxis] (-1.35,0)--(1.35,0);
  \draw[faxis] (0,-1.35)--(0,1.35);
  \draw[cray] (0,0)--(-0.546,1.091);
  \draw[cray] (0,0)--(-0.863,-0.863);
  \draw[ray] (0,0)--(1.22,0);
  \draw[ray] (0,0)--(0,1.22);
  \draw[ray] (0,0)--(-0.863,0.863);
  \draw[ray] (0,0)--(-1.22,0);
  \draw[ray] (0,0)--(0,-1.22);
  \node[bdia] at (1.22,0) {};
  \node[bdia] at (0,1.22) {};
  \fill[black!45] (-0.546,1.091) circle (1.15pt);
  \fill[figureInk] (-0.863,0.863) circle (1.15pt);
  \fill[figureInk] (-1.22,0) circle (1.15pt);
  \node[bdia] at (-0.863,-0.863) {};
  \fill[figureInk] (0,-1.22) circle (1.15pt);
  \fill[figureInk] (0,0) circle (1.15pt);
  \node[bead] at (0.488,0) {$1$};
  \node[bead] at (0.878,0) {$4$};
  \node[bead] at (0,0.671) {$5$};
  \node[bead] at (-0.474,0.474) {$6$};
  \node[bead] at (-0.671,0) {$2$};
  \node[bead] at (0,-0.488) {$3$};
  \node[bead] at (0,-0.878) {$7$};
  \node[font=\footnotesize] at (0,-1.58) {$\PP^2,\ (2,0)$};
\end{scope}
\draw[tarr] (-2.71,-13.6)--(-1.46,-13.6) node[midway,above=2pt,font=\footnotesize,align=center]{Relabel\\$(2\,5\,3\,6\,4)$};
\begin{scope}[shift={(0,-13.6)}]
  \draw[fgrid] (0,0) circle (1.22);
  \draw[faxis] (-1.35,0)--(1.35,0);
  \draw[faxis] (0,-1.35)--(0,1.35);
  \draw[cray] (0,0)--(-0.546,1.091);
  \draw[cray] (0,0)--(-0.863,-0.863);
  \draw[ray] (0,0)--(1.22,0);
  \draw[ray] (0,0)--(0,1.22);
  \draw[ray] (0,0)--(-0.863,0.863);
  \draw[ray] (0,0)--(-1.22,0);
  \draw[ray] (0,0)--(0,-1.22);
  \node[bdia] at (1.22,0) {};
  \node[bdia] at (0,1.22) {};
  \fill[black!45] (-0.546,1.091) circle (1.15pt);
  \fill[figureInk] (-0.863,0.863) circle (1.15pt);
  \fill[figureInk] (-1.22,0) circle (1.15pt);
  \node[bdia] at (-0.863,-0.863) {};
  \fill[figureInk] (0,-1.22) circle (1.15pt);
  \fill[figureInk] (0,0) circle (1.15pt);
  \node[bead] at (0.488,0) {$1$};
  \node[bead] at (0.878,0) {$2$};
  \node[bead] at (0,0.671) {$3$};
  \node[bead] at (-0.474,0.474) {$4$};
  \node[bead] at (-0.671,0) {$5$};
  \node[bead] at (0,-0.488) {$6$};
  \node[bead] at (0,-0.878) {$7$};
  \node[font=\footnotesize] at (0,-1.58) {$\PP^2,\ (2,0)$};
\end{scope}
\draw[tarr] (1.46,-13.6)--(3.92,-13.6) node[midway,above=2pt,font=\footnotesize,align=center]{Undo subdivision\\($\times 2$)};
\begin{scope}[shift={(5.38,-13.6)}]
  \draw[fgrid] (0,0) circle (1.22);
  \draw[faxis] (-1.35,0)--(1.35,0);
  \draw[faxis] (0,-1.35)--(0,1.35);
  \draw[ray] (0,0)--(1.22,0);
  \draw[ray] (0,0)--(0,1.22);
  \draw[ray] (0,0)--(-0.863,0.863);
  \draw[ray] (0,0)--(-1.22,0);
  \draw[ray] (0,0)--(0,-1.22);
  \draw[orig] (1.22,0) circle (3.6pt);
  \draw[orig] (1.22,0) circle (5.5pt);
  \fill[figureInk] (1.22,0) circle (1.15pt);
  \fill[figureInk] (0,1.22) circle (1.15pt);
  \fill[figureInk] (-0.863,0.863) circle (1.15pt);
  \fill[figureInk] (-1.22,0) circle (1.15pt);
  \fill[figureInk] (0,-1.22) circle (1.15pt);
  \fill[figureInk] (0,0) circle (1.15pt);
  \node[bead] at (0.488,0) {$1$};
  \node[bead] at (0.878,0) {$2$};
  \node[bead] at (0,0.671) {$3$};
  \node[bead] at (-0.474,0.474) {$4$};
  \node[bead] at (-0.671,0) {$5$};
  \node[bead] at (0,-0.488) {$6$};
  \node[bead] at (0,-0.878) {$7$};
  \node[font=\footnotesize] at (0,-1.58) {Original presentation $S$};
\end{scope}
\end{tikzpicture}
\caption{Execution of the algorithm of Section~\ref{sec:algorithm} for the Dynkin diagram automorphism $\pi$ of type $A_4^{(1)}$ in Example~\ref{ex:a4-algo}.
The notation is as in Figure~\ref{fig:qp6-algo}.}
\label{fig:a4-algo}
\end{figure}

\begin{example}[Factorization of the $q$-$\mathrm{P}_{\mathrm{VI}}$ time evolution]\label{ex:qp6-algo}
Blow up $2$ distinct points on each boundary component of the fan $(1,0),(0,1),(-1,0),(0,-1)$ of $\PP^1\times\PP^1$, assigning the labels $1,2 \mid 3,4 \mid 5,6 \mid 7,8$ in order (no boundary components are contracted).
With $H_1,H_2$ the two fiber classes ($H_1^2=H_2^2=0$, $H_1\cdot H_2=1$) and $E_1,\ldots,E_8$ the exceptional classes, the boundary components are
$D_0=H_1-E_1-E_2$, $D_1=H_2-E_3-E_4$, $D_2=H_1-E_5-E_6$, $D_3=H_2-E_7-E_8$
and the boundary sum $\delta=2H_1+2H_2-\sum_{i=1}^8 E_i$ satisfies $\delta^2=0$ (surface type $A_3^{(1)}$, symmetry type $D_5^{(1)}$).
Define the isometry $g$ of $\Pic(Y_S)$ by
\begin{align*}
 g(H_1)&=H_1+2H_2-E_1-E_2-E_5-E_6, & g(H_2)&=2g(H_1)+H_2-E_3-E_4-E_7-E_8,\\
 g(E_1)&=H_2-E_2,\quad g(E_2)=H_2-E_1, & g(E_5)&=H_2-E_6,\quad g(E_6)=H_2-E_5,\\
 g(E_3)&=g(H_1)-E_4,\quad g(E_4)=g(H_1)-E_3, & g(E_7)&=g(H_1)-E_8,\quad g(E_8)=g(H_1)-E_7
\end{align*}
The resulting isometry satisfies $g(D_j)=D_{j+2}$ ($j\in\Z/4\Z$, that is, $\eta=1$, $h=2$) and is admissible by Corollary~\ref{cor:auto}.
On the simple roots
$\alpha_0=E_1-E_2$, $\alpha_1=E_5-E_6$, $\alpha_2=H_2-E_1-E_5$, $\alpha_3=H_1-E_3-E_7$, $\alpha_4=E_3-E_4$, $\alpha_5=E_7-E_8$
it is the translation $g(\alpha_2)=\alpha_2+\delta$, $g(\alpha_3)=\alpha_3-\delta$ (fixing the others), the Jimbo--Sakai $q$-$\mathrm{P}_{\mathrm{VI}}$ time evolution \cite{js,sakai}.
Figure~\ref{fig:qp6-algo} shows the entire execution of the algorithm of this section on this $(S,S;g,1,2)$.
Starting from a $\PP^2$ state ($d=10$) obtained by star subdivisions at corners on both sides, the sequence strictly decreases $(W,M)$ at each stage and returns to $S$ via exactly $8$ mutations $1,2,5,6,3,4,7,8$, an $\mathrm{SL}_2(\Z)$ transformation, the label permutation $(1\,2)(3\,4)(5\,6)(7\,8)$, and a change of starting point ($h=2$).
\end{example}

\begin{example}[A Dynkin diagram automorphism of symmetry type $A_4^{(1)}$]\label{ex:a4-algo}
The algorithm in this section applies equally to elements expressed as products of reflections and to elements that cannot be so expressed, such as Dynkin diagram automorphisms.
For the five rays $(1,0),(0,1),(-1,1),(-1,0),(0,-1)$ obtained by star subdivision between $(0,1)$ and $(-1,0)$ in the fan of $\PP^1\times\PP^1$,
assign the interior-point labels $1,2 \mid 3 \mid 4 \mid 5 \mid 6,7$ (no boundary components are contracted).
With $e_c$ the exceptional class of this star subdivision, the boundary components are
$D_0=H_1-E_1-E_2$, $D_1=H_2-e_c-E_3$, $D_2=e_c-E_4$, $D_3=H_1-e_c-E_5$, $D_4=H_2-E_6-E_7$
and the boundary sum $\delta=2H_1+2H_2-e_c-\sum_{i=1}^7 E_i$ satisfies $\delta^2=0$ (surface and symmetry type $A_4^{(1)}$, $q$-$\mathrm{P}_{\mathrm{V}}$).
The order-$5$ automorphism $\pi(\alpha_i)=\alpha_{i+1}$ ($i\in\Z/5\Z$) that cyclically shifts the simple roots
$\alpha_0=E_1-E_2$, $\alpha_1=H_1+H_2-e_c-E_1-E_4-E_7$, $\alpha_2=E_7-E_6$, $\alpha_3=H_1-E_3-E_7$, $\alpha_4=H_2-E_1-E_5$
is given on $\Pic(Y_S)$ by
\begin{align*}
 \pi(H_1)&=H_1+H_2-E_1-E_7, & \pi(H_2)&=H_1+H_2-e_c-E_7,\\
 \pi(e_c)&=H_2-E_7, & \pi(E_1)&=H_1+H_2-e_c-E_1-E_7,\\
 \pi(E_7)&=H_1-E_7, & \pi(E_2,E_3,E_4,E_5,E_6)&=(E_4,E_5,E_6,E_2,E_3)
\end{align*}
It satisfies $\pi(D_j)=D_{j+2}$ ($j\in\Z/5\Z$, that is, $\eta=1$, $h=2$), so it is admissible by Corollary~\ref{cor:auto}.
Figure~\ref{fig:a4-algo} shows the entire execution of the algorithm of this section on this $(S,S;\pi,1,2)$.
The algorithm takes the branch with $1$ center of Proposition~\ref{prop:exit}(2) a total of $2$ times, giving a factorization into exactly $2$ mutations $7,1$, an $\mathrm{SL}_2(\Z)$ transformation, the cyclic label permutation $(2\,5\,3\,6\,4)$, and a change of starting point ($h=2$).
\end{example}

\section{Cluster transformations and admissible isometries}\label{sec:iso}
\subsection{Cluster transformations on seed tori}
For a toric presentation $S$ with label set $I$,
call the algebraic torus $\mathcal{X}_S=\Spec\C[X_i^{\pm1}\mid i\in I]$ the \emph{seed torus} of $S$,
with coordinate $X_i$ corresponding to label $i\in I$.
Define the \emph{exchange matrix} $\varepsilon=(\varepsilon_{ij})_{i,j\in I}$ of $S$ by $\varepsilon_{ij}=\det(v_i,v_j)$,
and call the labeled vector family $(v_i)_{i\in I}$ (or the corresponding exchange matrix $\varepsilon$) the \emph{seed} of the toric presentation $S$.
For mutation $S\to S'$ at label $k\in I$, the Fock--Goncharov mutation formula for $\mathcal{X}$-coordinates
\cite[Eq.~(13)]{fg} gives the birational map by the following pullback of coordinates $X'_i$ ($i\in I$) of the mutated toric presentation $S'$
\begin{equation}\label{eq:x}
  X'_k\longmapsto X_k^{-1},\qquad
  X'_i\longmapsto X_i X_k^{[\varepsilon_{ik}]_+}(1+X_k)^{-\varepsilon_{ik}}\quad(i\ne k).
\end{equation}
A label permutation permutes the variables, and reversal of orientation inverts every variable.
The other elementary operations fix the variables.
Write
$\mu_w:\mathcal{X}_S\dashrightarrow\mathcal{X}_T$ for the birational map obtained by composing these maps along a sequence $w:S\to T$ of elementary operations.
Let $\widehat{\mathcal{G}}(S,T)$ be the set of birational maps obtained this way and $\mathcal{G}(S,T)\subset\widehat{\mathcal{G}}(S,T)$ the subset obtained from sequences with no reversal of orientation.
Since the inverse of a mutation is represented by another mutation at the same label and an $\mathrm{SL}(N)$ transformation, and the other operations can be reversed as well,
we write $\mathcal{G}$ and $\widehat{\mathcal{G}}$ for the groupoids with toric presentations as objects and $\mathcal{G}(S,T)$ and $\widehat{\mathcal{G}}(S,T)$, respectively, as morphism sets from $S$ to $T$.
Write $\mathcal{L}$ and $\widehat{\mathcal{L}}$ for the lattice groupoids with the same toric presentations as objects and $\Adm(S,T)$ and $\widehat{\Adm}(S,T)$, respectively, as morphism sets from $T$ to $S$.

\subsection{Rational maps and lattice actions induced by operation sequences}
To compare the birational map $\mu_w$ of seed tori with the lattice action $w^*$, we vary the blowup centers in a family of surface pairs.
Write $z^m$ for the character of the algebraic torus $T_N=\Spec\C[M]$ corresponding to $m\in M$.
For a toric presentation $S$, set $m_i=\det(v_i,-)\in M$ for each $i\in I$, and let $c=(c_i)_{i\in I}\in(\C^\times)^I$ parametrize the blowup centers.
Since $m_i(v_i)=\det(v_i,v_i)=0$ and $m_i$ is primitive, $z^{m_i}$ gives a coordinate on the open orbit of the toric boundary component corresponding to $v_i\in\Sigma(1)$.
Let the point on this open orbit defined by $1+c_i z^{m_i}=0$ be the center with label $i$,
and consider the surface pair $(Y_{S,c},D_{S,c})$ constructed in Section~\ref{sec:setup}.
We let $c\in(\C^\times)^I$ range over the dense open subset on which distinct labels $i\ne j$ on the same boundary component have distinct centers (that is, $c_i\ne c_j$ if $v_i=v_j$).
Define a rational map $J_{S,c}:Y_{S,c}\dashrightarrow\mathcal{X}_S$ on the open torus $T_N$ by
\begin{equation}\label{eq:evaluation}
              J_{S,c}(z)_i=c_i z^{m_i}\qquad(i\in I).
\end{equation}
For every nonempty Zariski open subset $U\subset(\C^\times)^I$,
the union of images $\bigcup_{c\in U} J_{S,c}(T_N)$ contains $\{J_{S,c}(1)\mid c\in U\}=U$ and is therefore dense in $\mathcal{X}_S$.

\begin{lemma}\label{lem:wordmodel}
For a finite sequence $w:S\to T$ of elementary operations there is a nonempty Zariski open subset $U_w\subset(\C^\times)^I$
on which for each $c\in U_w$ the target centers $c_w$ and an isomorphism
$f_w:(Y_{S,c},D_{S,c})\to(Y_{T,c_w},D_{T,c_w})$ of surface pairs are determined, with
\[
           J_{T,c_w}\circ f_w=\mu_w\circ J_{S,c}.
\]
The action induced by $f_w$ on the Picard lattice and boundary agrees with $w^*$.
\end{lemma}
\begin{proof}
A subdivision is a blowup at a node and an $\mathrm{SL}(N)$ transformation is a toric isomorphism. Mutation is an elementary transformation of a ruled surface
\cite[Lemma~3.2]{ghkbir}, and with $z'^{\,m}$ ($m\in M$) the mutated torus characters, $v'_i$ ($i\in I$) the new assignments of labels, $m'_i=\det(v'_i,-)\in M$, and $\varepsilon_{ik}=\det(v_i,v_k)=m_i(v_k)$ the exchange matrix entries, we have
\[
 c'_k=c_k^{-1},\qquad c'_i=c_i c_k^{[\varepsilon_{ik}]_+}\ (i\ne k),\qquad
 z'^{\,m}\longmapsto z^m(1+c_k z^{m_k})^{-m(v_k)}\quad(m\in M) .
\]
Thus the pullback of $c'_i z'^{\,m'_i}$ corresponding to $X'_i$ agrees with \eqref{eq:x}. The strict transform of the fiber through the blowup point becomes the mutated exceptional curve $E'_k$,
and comparing total transforms gives \eqref{eq:mutE}--\eqref{eq:mutD}. Contract the corresponding boundary components in the specified order,
and compose on the common dense open subset $U_w$ where all interior points are distinct at every stage of the sequence.
\end{proof}

\begin{lemma}[Comparison of two operation sequences]\label{lem:comparison}
For sequences of elementary operations $w,w':S\to T$ between the same two toric presentations $S,T$, we have
\[
       \mu_w=\mu_{w'}\quad\Longleftrightarrow\quad w^*=(w')^*.
\]
\end{lemma}
\begin{proof}
For each $c\in U$ in the intersection $U=U_w\cap U_{w'}$ of the open subsets from Lemma~\ref{lem:wordmodel}, set $\psi=f_{w'}\circ f_w^{-1}:(Y_{T,c_w},D_{T,c_w})\to(Y_{T,c_{w'}},D_{T,c_{w'}})$. If $\mu_w=\mu_{w'}$, then
$J_{T,c_w}=J_{T,c_{w'}}\circ\psi$ gives $\psi^*(z^{m_i})/z^{m_i}=(c_w)_i/(c_{w'})_i\in\C^\times$ for each $i\in I$.
Since $(m_i)_{i\in I}$ spans a finite-index sublattice of $M$, for every $m\in M$ there is a positive integer $k$ with
$(\psi^*(z^m)/z^m)^k=\psi^*(z^{km})/z^{km}\in\C^\times$, so $\psi^*(z^m)/z^m\in\C^\times$. Hence $\psi$ is a torus translation. It matches the center equations for each label and the boundary orientations, so $w^*=(w')^*$.

Conversely, if $w^*=(w')^*$, then $\psi$ acts as the identity on the Picard lattice and preserves the boundary orientation.
Thus, when the boundary contractions are reversed, the corresponding node at each stage is fixed, and $\psi$ lifts to the surfaces before contraction $\widetilde{Y}_{T,c_w}\to\widetilde{Y}_{T,c_{w'}}$.
Since the interior points blown up are all distinct, each $E_i$ is an irreducible $(-1)$-curve and is unique in its class. After contracting these curves,
$\psi$ descends to a toric automorphism fixing the numbered fan. Since two adjacent rays determine a basis of $N$, the remaining action is a translation matching the centers.
Therefore $\mu_w$ and $\mu_{w'}$ agree on the image of $J_{S,c}$ for every $c\in U$, and density gives $\mu_w=\mu_{w'}$.
\end{proof}

\begin{theorem}\label{thm:iso}
For any two toric presentations $S,T$, the correspondence with lattice actions induces a bijection
\[
      \widehat{\mathcal{G}}(S,T)\ \longrightarrow\ \widehat{\Adm}(S,T),\qquad
                 \mu_w\longmapsto w^*
\]
and its restriction to sequences with no reversal of orientation gives a bijection $\mathcal{G}(S,T)\to\Adm(S,T)$.
This correspondence sends concatenation of operation sequences to composition of lattice actions, and a sequence realizing the inverse correspondence can be computed
by the procedure of Section~\ref{sec:algorithm}. Thus $\widehat{\mathcal{G}}^{\op}\simeq\widehat{\mathcal{L}}$ and $\mathcal{G}^{\op}\simeq\mathcal{L}$.
\end{theorem}
\begin{proof}
By Lemma~\ref{lem:positive}, the map takes values in $\widehat{\Adm}(S,T)$ (in $\Adm(S,T)$ when there is no reversal of orientation).
Lemma~\ref{lem:comparison} gives well-definedness and injectivity, and Theorem~\ref{main:alg} gives surjectivity and constructs the operation sequence.
\end{proof}

\begin{corollary}\label{cor:test}
Set $R_S=\bigoplus_{j\in\Z/n\Z}\Z D_j^S\subset\Pic(Y_S)$ and $R_T=\bigoplus_{j\in\Z/n\Z}\Z D_j^T\subset\Pic(Y_T)$ for the sublattices spanned by the boundary component classes of $S,T$, respectively.
Write $g,g'$ for the isometries induced by two sequences $w,w':S\to T$.
The equality $\mu_w=\mu_{w'}$ holds if and only if the orientation signs agree and
there is some $j\in\Z/n\Z$ with $g(D^T_j)=g'(D^T_j)$ and $g|_{R_T^\perp}=g'|_{R_T^\perp}$.
\end{corollary}
\begin{proof}
The sign and the image of $D^T_j$ determine the cyclic shift, so $g,g'$ agree on $R=R_T\otimes\Q$.
If $R$ is nondegenerate, then $R+R^\perp=\Pic(Y_T)\otimes\Q$. If it is degenerate, the signature implies that $R\cap R^\perp=\Q\xi$ is an isotropic line, and
$g^{-1}g'$ fixes $R+R^\perp=\xi^\perp$ pointwise. If $y\cdot\xi\ne0$, its image is of the form $y+t\xi$,
and preservation of the square gives $t=0$. The conclusion now follows from Lemma~\ref{lem:comparison}.
\end{proof}

\subsection{Maps between symplectic leaves}\label{sec:special}
Let $Q_S=R_S^\perp=\langle D_j^S\rangle^\perp\subset\Pic(Y_S)$ be the sublattice orthogonal to the boundary of the toric presentation $S$.
Writing the isomorphism between $\ker(v)$ and $Q_S$ \cite[Prop.~3.8]{mizuno} (\cite[Thm.~5.5]{ghkbir} in the unimodular case) in the reverse direction gives
\begin{equation}\label{eq:kernel}
 Q_S\xrightarrow{\ \sim\ }\ker(v:\Z^I\to N),\qquad \lambda\longmapsto(\tilde\lambda\cdot E_i)_{i\in I}.
\end{equation}
Here $\tilde\lambda=\pi_S^*(\lambda)\in\Pic(\widetilde{Y}_S)$. Blowing up a node adds the exceptional class to the sublattice spanned by the boundary component classes, and total transform identifies the orthogonal complements.
Writing $(\lambda_i)_{i\in I}\in\ker(v)$ for the vector corresponding to $\lambda\in Q_S$ under this isomorphism and setting $X^\lambda=\prod_{i\in I} X_i^{\lambda_i}$, we obtain a Casimir function $X^\lambda$ for the Poisson bracket $\{X_i,X_j\}=\varepsilon_{ij}X_iX_j$ on the seed torus $\mathcal{X}_S$.
For a character $a:Q_S\to\C^\times$, define the symplectic leaf on which these values are fixed by $a$ as $\mathcal{X}_{S,a}=\{X\in\mathcal{X}_S\mid X^\lambda=a(\lambda)\ (\lambda\in Q_S)\}$.

For any toric presentation $S$ and centers $c\in(\C^\times)^I$, define the surface pair $(Y_{S,c},D_{S,c})$ by blowing up the centers, using successive blowups on the strict transform of the boundary in increasing label order when distinct labels have the same center.
Restricting line bundles in $Q_S$ to $D_{S,c}$ gives the period map $\varphi_{S,c}:Q_S\to\Pic^0(D_{S,c})\simeq\C^\times$.
Here $\Pic^0(D_{S,c})\simeq\C^\times$ is the isomorphism obtained by multiplying the gluing constants at the nodes of the cycle $D_{S,c}$ in cyclic order, so reversing the orientation of the boundary inverts the period.
Moving the centers from $c$ to $c'$ gives \cite[Prop.~2.9]{ghkmod}
\begin{equation}\label{eq:period}
 \varphi_{S,c'}(\lambda)/\varphi_{S,c}(\lambda)=\prod_{i\in I}(c'_i/c_i)^{-\lambda_i}.
\end{equation}
Indeed, the restriction of the total transform of $E_i$ is the divisor corresponding to the center point even when centers coincide.
Centers on the same symplectic leaf $\mathcal{X}_{S,a}$ are related by a torus translation, and by \eqref{eq:period}, equality of the leaves $\mathcal{X}_{S,a}$ is equivalent to equality of periods.
Thus for $x=(S,a)$, choose $c\in\mathcal{X}_{S,a}$, abbreviate $(Y_{S,c},D_{S,c})$ to $(Y_x,D_x)$, and set $\varphi_x=\varphi_{S,c}$ for the period map, which is independent of the choice of $c$.
Also, the rational map $J_{S,c}$ of \eqref{eq:evaluation} is $z\mapsto(c_i z^{m_i})_{i\in I}$ on the open torus, and on function fields
it gives the quotient by the finite group $T_x=\Hom(M/\sum_{i\in I}\Z m_i,\C^\times)\subset T_N$.

For $y=(T,b)$, let $\widehat{\Adm}\vphantom{\Adm}^{\mathrm{sp}}(x,y)$ consist of $(g,\eta,h)\in\widehat{\Adm}(S,T)$ satisfying $\varphi_y(\lambda)=\varphi_x(g\lambda)^\eta$ for every $\lambda\in Q_T$.
Call a smooth rational $(-2)$-curve disjoint from $D_x$ an \emph{interior $(-2)$-curve},
and let $W_x$ be the subgroup of $\mathrm{O}(\Pic(Y_S))$ generated by the reflections $s_\alpha(\gamma)=\gamma+(\gamma\cdot\alpha)\alpha$ in their classes $\alpha\in Q_S$.
Each reflection fixes the boundary component classes and satisfies $\varphi_x(\alpha)=1$, so viewing reflections as $(s_\alpha,1,0)$ gives $W_x\subset\widehat{\Adm}\vphantom{\Adm}^{\mathrm{sp}}(x,x)$.
Let $\widehat{\mathcal{G}}^{\mathrm{sp}}(x,y)$ be the set of maps obtained by restricting sequences of elementary operations $S\to T$ that birationally map $\mathcal{X}_{S,a}$ to $\mathcal{X}_{T,b}$.
Since $v_k\ne0$ at each mutation, $X_k$ is nonconstant on the symplectic leaf at that stage, so the mutation and its inverse can be restricted to dense open subsets.

\begin{theorem}\label{thm:special}
For any $x=(S,a)$, $y=(T,b)$ there are natural bijections
\begin{equation}\label{eq:special}
 \widehat{\mathcal{G}}^{\mathrm{sp}}(x,y)\ \simeq\ W_x\backslash\widehat{\Adm}\vphantom{\Adm}^{\mathrm{sp}}(x,y)\
 \simeq\ \Isom\bigl((Y_x,D_x),(Y_y,D_y)\bigr)/T_x.
\end{equation}
The rightmost term consists of isomorphisms preserving the boundary as a set, modulo composition with $T_x$ on the source.
Each coset has exactly one representative sending $\Nef(Y_y)$ to $\Nef(Y_x)$,
given by pullback under the corresponding isomorphism. These bijections are compatible with concatenation of operation sequences and composition of maps, with the middle term composed in pullback order.
Restricting to sequences without orientation reversal ($\eta=1$) corresponds on the right to the subset of isomorphisms preserving the boundary orientation.
\end{theorem}
\begin{proof}
Fix centers $c\in\mathcal{X}_{S,a}$ and $d\in\mathcal{X}_{T,b}$ that determine $(Y_x,D_x)=(Y_{S,c},D_{S,c})$ and $(Y_y,D_y)=(Y_{T,d},D_{T,d})$,
and also write $f^*$ for the isometry with a boundary correspondence induced by an isomorphism $f$ of surface pairs.
For a single mutation at label $k$, with $m_0\in M$ chosen to satisfy $m_0(v_k)=1$ and with $t=z^{m_k}$, $u=z^{m_0}$, and $s=1+c_kt$,
the graph closure ($u=su'$) of the elementary transformation $t'=t$, $u'=u/s$ from Lemma~\ref{lem:wordmodel} gives a common surface obtained by blowing up $(s,u)=(0,0)$ on the source and $(s,1/u')=(0,0)$ on the target.
Temporarily putting $k$ first among the labels at its point on both sides makes the strict transforms of the two sections correspond and lets us blow up the remaining centers on the same fiber ($c'_i=c_i$ when $v_i=\pm v_k$) successively in the same order on the corresponding sections, with comparison of total transforms giving \eqref{eq:mutE}--\eqref{eq:mutD}.
Interchanging the blowup order of adjacent labels $i,j$ at the same point gives the strict transform of the first exceptional curve away from the boundary, an interior $(-2)$-curve $\alpha=E_i-E_j$ surviving after contraction, and changes the correspondence of total transforms by $s_\alpha$.
Since label permutations work similarly and the other elementary operations induce isomorphisms near the interior points, any sequence $w:S\to T$ gives final centers $c_w\in(\C^\times)^I$ and an isomorphism of pairs $f_w:(Y_{S,c},D_{S,c})\to(Y_{T,c_w},D_{T,c_w})$.
Isomorphisms of pairs match the interior $(-2)$-curves, so all intermediate reflections can be moved to the source, giving $f_w^*\in W_x w^*$ and $J_{T,c_w}\circ f_w=(\mu_w|_{\mathcal{X}_{S,a}})\circ J_{S,c}$.

Set $w^*=(g,\eta,h)$. Since $W_x$ fixes $\varphi_x$, restricting $f_w$ to the boundary gives $\varphi_{T,c_w}(\lambda)=\varphi_x(g\lambda)^\eta$ ($\lambda\in Q_T$),
and, by surjectivity of $J_{S,c}:T_N\to\mathcal{X}_{S,a}$ and \eqref{eq:period}, $\mu_w$ maps $\mathcal{X}_{S,a}$ to $\mathcal{X}_{T,b}$ if and only if $w^*\in\widehat{\Adm}\vphantom{\Adm}^{\mathrm{sp}}(x,y)$.
For any $(g,\eta,h)\in\widehat{\Adm}\vphantom{\Adm}^{\mathrm{sp}}(x,y)$, choose a sequence $w$ with $w^*=(g,\eta,h)$ by Theorem~\ref{thm:iso},
and compose with a translation $\tau\in T_N$ sending $c_w\in\mathcal{X}_{T,b}$ to $d$.
Since $J_{T,d}\circ\tau=J_{T,c_w}$, the map $f=\tau\circ f_w:(Y_x,D_x)\to(Y_y,D_y)$ satisfies $f^*\in W_x w^*$, $f^*\Nef(Y_y)=\Nef(Y_x)$, and $J_{T,d}\circ f=(\mu_w|_{\mathcal{X}_{S,a}})\circ J_{S,c}$, and $f^* W_y (f^*)^{-1}=W_x$ gives $g W_y g^{-1}=W_x$.
By \cite[Lemma~2.15, Thm.~3.2]{ghkmod}, the identity is the only element of $W_x$ preserving $\Nef(Y_x)$, so there is a unique representative in each coset sending $\Nef(Y_y)$ to $\Nef(Y_x)$.
Conversely, for any isomorphism $f:(Y_x,D_x)\to(Y_y,D_y)$, the total transform $\ell$ of the line class in Lemma~\ref{lem:positive} is nef even when centers coincide, so \eqref{eq:exc-crit} and \cite[Lemma~2.4(i)]{friedman} give that the effective numerical exceptional classes on $Y_{S,c}$ are precisely $\mathcal{E}_S$, and ample divisors lie in $\mathcal{P}_S$.
Hence $f^*$ belongs to $\widehat{\Adm}\vphantom{\Adm}^{\mathrm{sp}}(x,y)$ and is itself the representative of its coset that sends $\Nef(Y_y)$ to $\Nef(Y_x)$.

An automorphism $\phi\in\Aut(Y_x,D_x)$ in the kernel of the action on $\Pic(Y_x)$ and on the boundary correspondence acts as the identity on $\Pic(Y_x)$ and preserves the boundary orientation, so it lifts to $\widetilde{Y}_{S,c}$ while preserving the node and both branches at each stage, including when $n=1,2$.
Contracting the exceptional curves of the interior blowups in decreasing label order, at each stage the exceptional curve is fixed because it is an irreducible $(-1)$-curve unique in its class, so the automorphism descends to a translation fixing the boundary components and all the centers, that is, an element of $T_x$.
Conversely, the elements of $T_x$ lift and act trivially, so this kernel equals $T_x$, and pullback gives a bijection $\Isom\bigl((Y_x,D_x),(Y_y,D_y)\bigr)/T_x\xrightarrow{\sim} W_x\backslash\widehat{\Adm}\vphantom{\Adm}^{\mathrm{sp}}(x,y)$.
Also, since $J_{T,d}$ gives the quotient by $T_y$ on function fields and $f$ identifies the above kernels by conjugation so that $f^{-1}T_y f=T_x$, for two isomorphisms $f,f'$ we have $J_{T,d}\circ f=J_{T,d}\circ f'\iff f'f^{-1}\in T_y\iff f^{-1}f'\in T_x$.
By the surjectivity of $J_{S,c}$, two operation sequences agree on $\mathcal{X}_{S,a}$ if and only if the corresponding isomorphisms have the same pullback, giving \eqref{eq:special}.
Since composition of isomorphisms gives composition of pullbacks and $g W_y g^{-1}=W_x$ also holds, the bijections are compatible with composition, and by Theorem~\ref{thm:iso} the restriction to $\eta=1$ corresponds to orientation-preserving isomorphisms.
\end{proof}

\section{Square-zero anticanonical cycles and \texorpdfstring{$q$}{q}-Painlevé symmetries}\label{sec:null}
\subsection{Toric presentations and the Casimir function \texorpdfstring{$q$}{q}}
Let $Y$ be a smooth projective rational surface, and let $D=\sum_{j\in\Z/n\Z}D_j$ be
a reduced cycle linearly equivalent to $-K_Y$ (its only singularities are ordinary nodes, and each component has normalization $\PP^1$).
Such a surface pair is called a log Calabi--Yau pair (Looijenga pair) \cite{looijenga,ghkmod}. Equip the boundary with a cyclic order and an orientation.
Also write $D_j$ for the class of the component $D_j$ in $\Pic(Y)$.
Assume that the boundary sum $\delta=[D]\in\Pic(Y)$ is nef and $\delta^2=0$. Then $\delta$ is primitive.
Indeed, a minimal rational surface has $K^2=8$ or $9$, so $Y$ has a $(-1)$-curve $E$, and adjunction gives $\delta\cdot E=1$.
Since the nonnegative terms $\delta\cdot D_j\geq0$ sum to $0$, each term is $0$. Therefore the intersection numbers of the boundary components for $n\geq3$ are
\[
 D_i\cdot D_j=
 \begin{cases}
  -2&(i=j),\\
  1&(i-j=\pm1),\\
  0&(\text{otherwise})
 \end{cases}
 \qquad(i,j\in\Z/n\Z)
\]
For $n=2$ we have $D_0^2=D_1^2=-2$ and $D_0\cdot D_1=2$, and for $n=1$ we have $D_0^2=0$.
By the toric model theorem for log Calabi--Yau pairs, after finitely many blowups at nodes of $D$, the pair $(Y,D)$ can be presented as a blowup
at smooth points (interior points) on the boundary components of a toric surface \cite[Lemma~1.3]{ghkmod}. Index these blowups at interior points by a label set $I=\{1,\ldots,r\}$,
and use the reverse of the node blowup order as the order of boundary contractions.

The vectors $(v_i)_{i\in I}$ span $N\otimes\Q$. Otherwise, for some primitive vector $u\in N$ we have $v_i=\pm u$ for all $i\in I$,
and in a fan with both rays $\pm u$ added as needed these give the two sections of a ruling. The total transform $\tilde\delta$ of $\delta$ is a linear combination of boundary components with positive coefficients and hence meets a general fiber positively.
On the other hand, a special toric fiber is a sum, with multiplicities, of boundary components without interior blowup points,
each of which has intersection number $0$ with $\tilde\delta$. This is a contradiction. Hence we obtain a toric presentation $S$ of Definition~\ref{def:presentation} with $\Pic(Y)\simeq\Pic(Y_S)$,
and by \eqref{eq:rank}, $\rk\Pic(Y)=10$ and the number of labels is $r=12-n$.

Set $Q=Q_S$. The boundary sum $\delta$ belongs to $Q$ because it is orthogonal to every $D_j$ ($j\in\Z/n\Z$). Writing $(\delta_i)_{i\in I}$ for its image under \eqref{eq:kernel}, we see that $\delta_i$ is
the weight of the boundary component at ray $v_i$ in the total transform of $\delta$.
The weights of the components surviving contraction start at $1$, and a component inserted by blowing up a node receives the sum of the weights of the two adjacent components.
Hence $\delta_i>0$ and $\sum_{i\in I}\delta_i v_i=0$.
The Casimir function corresponding to the primitive class $\delta$ is
\begin{equation}\label{eq:q}
                       q=X^\delta=\prod_{i\in I} X_i^{\delta_i}.
\end{equation}

\subsection{Comparison of toric presentations with the same exchange matrix}\label{sec:fulltorus}
For the log Calabi--Yau pair $(Y,D)$ of the previous subsection, let $\widehat{\mathrm{O}}(\Pic(Y),D)$ be the group of pairs $(g,\eta)\in\mathrm{O}(\Pic(Y))\times\{\pm1\}$
for which there exists $h\in\Z/n\Z$ with $g(D_j)=D_{\eta j+h}$ ($j\in\Z/n\Z$),
and write $\mathrm{O}(\Pic(Y),D)$ for the subgroup with sign $+1$.
For two toric presentations $S,T$ with the same number $n$ of components, write $\widehat{\Isom}_\partial(\Pic(Y_T),\Pic(Y_S))$ for the set of isometries with a boundary correspondence $(g,\eta,h)$
and $\Isom_\partial(\Pic(Y_T),\Pic(Y_S))$ for the subset preserving the boundary orientation.
In the groupoid $\widehat{\mathcal{C}}$ and group $\widehat{\Gamma}_\varepsilon$ introduced in the introduction (and in $\mathcal{C}$ and $\Gamma_\varepsilon$, which use only mutations and permutations, with $\varepsilon=\varepsilon_S$),
the product is composition of maps, and inversion of the variables ($X_i\mapsto X_i^{-1}$) also replaces the exchange matrix by $-\varepsilon$.

\begin{proof}[Proof of Theorem~\textup{\ref{main:qgroupoid}}]
In Theorem~\ref{thm:iso} the source and target toric presentations were fixed.
To prove Theorem~\ref{main:qgroupoid}, we show that in the square-zero case two presentations with the same exchange matrix can be connected by operations inducing the identity map on the seed torus.
Apply to $S$ a sequence of operations from $\varepsilon_S$ to $\varepsilon_T$, and let $U$ be the final toric presentation.
The presentations $U,T$ have the same labeled exchange matrix, and the number $r$ of labels gives the same number $n=12-r$ of boundary components on both sides.
Since all $\det(v_i,v_j)$ agree, there is a unique rational linear isomorphism (of determinant $1$) matching the vectors $v_i$ by label, which identifies $N_v=\sum_{i\in I}\Z v_i$ and the volume form $\det$.
Under this identification, write $N_U,N_T\subset N_v\otimes\Q$ for the integral lattices of $U,T$, and set $V_\R=N_v\otimes\R$.
For either of $U,T$, use the weights $a_u\in\Z_{>0}$ in the total transform $\tilde\delta=\sum_{u\in\Sigma(1)} a_u B_u$ of $\delta$
to define a piecewise-linear function $h:V_\R\to\R$ by setting $h(u)=a_u$ for each ray $u\in\Sigma(1)$ and extending linearly on each $2$-dimensional cone of $\Sigma$.
Setting $r_u=\#\{i\in I\mid v_i=u\}$ and writing $\ell_-,\ell_+\in V_\R^*$ for the slopes of $h$ on the cones before and after the ray $u\in\Sigma(1)$, we have
\begin{equation}\label{eq:slope-jump}
 \ell_+-\ell_-=r_u h(u)\det(u,-).
\end{equation}
Indeed, if $u_-,u,u_+$ are successive rays in counterclockwise order and $u_-+u_+=b_u u$,
Section~\ref{sec:setup} gives $B_u^2=-b_u-r_u$, and $\tilde\delta\cdot B_u=0$ gives $a_{u_-}+a_{u_+}-b_u a_u=r_u a_u$.
The left side equals $(\ell_+-\ell_-)(u_+)$, and since both sides are $0$ on $u$ and $\det(u,u_+)=1$, we obtain \eqref{eq:slope-jump}. In particular, $h$ can bend only at labeled rays ($r_u>0$).

Write $h_U,h_T$ for the functions corresponding to $U,T$.
Since $h_T$ also bends only at labeled rays, it is linear on each cone of the fan $\Sigma_U$ of $U$, and by \eqref{eq:slope-jump} the list $(h_T(u))_{u\in\Sigma_U(1)}$ lies in the kernel of the boundary intersection matrix $(B_u\cdot B_w)_{u,w\in\Sigma_U(1)}$.
The kernel of the intersection matrix of the boundary components surviving contraction is the $1$-dimensional space spanned by $\delta$, and since each blowup at a node adds an orthogonal summand of square $-1$, the kernel before contraction is also $1$-dimensional.
Hence $h_T$ is a real multiple of $h_U$.
On the other hand, both $(h_U(v_i))_{i\in I}$ and $(h_T(v_i))_{i\in I}$ are images of the primitive class $\delta$ under \eqref{eq:kernel},
and since $\Z^I/\ker(v)\simeq\im(v)$ is free, they are lists of positive integers with greatest common divisor $1$. Thus $h_U=h_T$, and we write $h$ for this function.
For each region of linearity $\sigma$ of $h$ (a cone bounded by labeled rays), define $e_\sigma\in V_\R$ by $h|_\sigma=\det(e_\sigma,-)$.
Each $\sigma$ contains a $2$-dimensional cone of $\Sigma_U$ whose two bounding rays form a basis of $N_U$ on which $h$ takes integer values, so the unimodularity of $\det$ gives $e_\sigma\in N_U$.
By \eqref{eq:slope-jump}, the difference when crossing each ray $u$ is $e_+-e_-=r_u h(u)u\in N_v$,
so the sublattice $N'=N_v+\Z e_\sigma\subset N_U$ is independent of the choice of $\sigma$ and contains all $e_\sigma$.
Writing $d=[N_U:N']$ for the index, the $\det$ of any two elements of $N'$ is a multiple of $d$, so choosing a region $\sigma_i$ adjacent to each $v_i$, $i\in I$, gives $d\mid\det(e_{\sigma_i},v_i)=h(v_i)$.
Since $\gcd_{i\in I} h(v_i)=1$, we have $d=1$, that is, $N_U=N_v+\Z e_\sigma$, and the same equality holds for $N_T$, giving $N_U=N_T$.

When we use this integral lattice isomorphism to refine the fans of $U,T$ by a common star subdivision, the weight of a ray $u_1+u_2$ inserted by a star subdivision is the sum of the weights of the two adjacent rays,
so the coefficient of each ray $u$ in the total transform of $\delta$ after subdivision equals $h(u)$ on both sides.
The rays with coefficient $1$ correspond precisely to the boundary components that survive contraction, so these components agree for both toric presentations.
Since the $\mathrm{SL}(N)$ transformation, common subdivisions and their inverses, changes of starting point, and reordering of contractions used here all induce the identity map on the seed torus and preserve orientation, the original morphism $\varepsilon_S\to\varepsilon_T$ lifts to a morphism $S\to T$.

Thus the forgetful functor extracting the exchange matrix from the full subgroupoid of $\mathcal{G}$ (and of $\widehat{\mathcal{G}}$) on toric presentations with square-zero anticanonical cycles to $\mathcal{C}$ (and to $\widehat{\mathcal{C}}$) is faithful because morphisms are compared on both sides as the same birational maps of seed tori, full by the lifting above, and surjective on objects, so it is an equivalence of categories.
In the square-zero case, all isometries with a boundary correspondence are admissible by Corollary~\ref{cor:auto}.
Thus restricting the contravariant equivalence of Theorem~\ref{thm:iso} to the square-zero case gives isometries with a boundary correspondence as the morphisms on the lattice side, with the ordinary version using those preserving the boundary orientation.
On the lattice side the functor sending a toric presentation $S$ to the pair $(\Pic(Y_S),D_S)$ induces a bijection on each morphism set and is surjective on objects, so it is an equivalence of categories.
Composing these equivalences gives Theorem~\ref{main:qgroupoid}.
\end{proof}

\begin{remark}[Comparison with Sakai's group of Cremona isometries]\label{rem:cremona}
For a generic log Calabi--Yau pair $(Y,D)$ with no interior $(-2)$-curves, Sakai's group of Cremona isometries $\mathrm{Cr}(Y)$ is defined as
the group of isometries of $\Pic(Y)$ preserving $K_Y=-[D]$ and the monoid of effective divisors \cite{sakai}.
By Corollary~\ref{cor:auto}, an isometry permuting the boundary components $D_j$ ($j\in\Z/n\Z$) and preserving intersection numbers is admissible, and since there are no interior $(-2)$-curves, it also preserves the monoid of effective divisors.
Hence $\mathrm{Cr}(Y)$ agrees with the group of such isometries.
Consider the forgetful homomorphism $\widehat{\mathrm{O}}(\Pic(Y),D)\to\mathrm{Cr}(Y)$, $(g,\eta)\mapsto g$.
For $n\geq3$ (the $8$ types from $E_6^{(1)}$ onward), boundary orientation reversal $j\mapsto -j+h$ is distinct from a cyclic shift, so $g$ determines the sign $\eta$ uniquely,
giving $(\widehat{\Gamma}_\varepsilon)^\op\simeq\widehat{\mathrm{O}}(\Pic(Y),D)\simeq\mathrm{Cr}(Y)$ (the conjecture stated immediately after \cite[Thm.~3.1]{bgm}).
In this case $(\Gamma_\varepsilon)^\op\simeq\mathrm{O}(\Pic(Y),D)$ is the index-$2$ subgroup preserving the orientation and $q$.
For $n=1,2$ (types $E_8^{(1)},E_7^{(1)}$), we have $-j\equiv j\pmod n$ on $\Z/n\Z$, so the condition $g(D_j)=D_{\eta j+h}$ is independent of $\eta$, and we have
\[
 (\Gamma_\varepsilon)^\op\simeq\mathrm{O}(\Pic(Y),D)\simeq\mathrm{Cr}(Y),\qquad
 (\widehat{\Gamma}_\varepsilon)^\op\simeq\widehat{\mathrm{O}}(\Pic(Y),D)\simeq\mathrm{Cr}(Y)\times\{\pm1\}.
\]
The additional central element $(\mathrm{id},-1)$ of order $2$ in the extension acts as the identity on $\Pic(Y)$ while reversing the orientation of the boundary cycle $D$ (exchanging the two branches of the node for $n=1$ and the two nodes for $n=2$), and acts on the Casimir function by $q\mapsto q^{-1}$.
\end{remark}

The action on Casimir functions is $X^\lambda\mapsto X^{\eta g(\lambda)}$ \cite[Thm.~3.35]{mizuno}.
Indeed, since $(\lambda_i)_{i\in I}\in\ker(v)$, we have $\sum_{i\in I}\lambda_i v_i=0$, so the binomial exponents in \eqref{eq:x} cancel. In particular $q\mapsto q^\eta$,
and if $\eta=1$ and $g(\lambda)=\lambda+j\delta$ for some integer $j$, the action is $X^\lambda\mapsto q^j X^\lambda$.
Applying the factorization of Section~\ref{sec:algorithm} to such a translation $g$ gives the time evolution between symplectic leaves as a sequence of mutations.
For example, the $q$-$\mathrm{P}_{\mathrm{VI}}$ time evolution of Example~\ref{ex:qp6-algo} induces $X^{\alpha_2}=X_1X_5\mapsto q X^{\alpha_2}$ and $X^{\alpha_3}=X_3X_7\mapsto q^{-1}X^{\alpha_3}$ on Casimir functions and fixes the other $X^{\alpha_i}$.

\subsection{Restriction to a symplectic leaf and its kernel}
For the toric presentation $S$ constructed in Section 5.1 and its exchange matrix $\varepsilon=\varepsilon_S$, fix a character $a:Q_S\to\C^\times$ and $x=(S,a)$.
Let $\widehat{\Gamma}_{\varepsilon,a}$ be the subgroup of $\widehat{\Gamma}_\varepsilon$ preserving the symplectic leaf $\mathcal{X}_{S,a}$,
and $\widehat{\Gamma}_{\varepsilon,a}^{\mathrm{sp}}$ the image of restriction to $\mathcal{X}_{S,a}$.
By Theorem~\ref{main:qgroupoid}, we have $(\widehat{\Gamma}_{\varepsilon,a})^\op\simeq\widehat{\Adm}\vphantom{\Adm}^{\mathrm{sp}}(x,x)$.
Here $W_x$ is a normal subgroup of $\widehat{\Adm}\vphantom{\Adm}^{\mathrm{sp}}(x,x)$, so Theorem~\ref{thm:special} gives for this exchange matrix
\[
 (\widehat{\Gamma}_{\varepsilon,a}^{\mathrm{sp}})^\op \simeq \widehat{\Adm}\vphantom{\Adm}^{\mathrm{sp}}(x,x)/W_x \simeq
 \bigl(\Aut(Y_x,D_x)/T_x\bigr)^\op.
\]
In particular, the kernel of the homomorphism $\widehat{\Gamma}_{\varepsilon,a}\to\widehat{\Gamma}_{\varepsilon,a}^{\mathrm{sp}}$ corresponds to $W_x$.

\begin{example}[A $4$-component boundary and specialization]\label{ex:square}
In the toric presentation $S$ with $4$ boundary components in Example~\ref{ex:qp6-algo}, the boundary sum $\delta=2H_1+2H_2-\sum_{i=1}^{8}E_i$ is primitive and nef, with $\delta^2=0$ and $q=X_1\cdots X_8$. For the two interior points $1,2$ on component $1$,
$\beta=E_1-E_2$ is orthogonal to the boundary and has square $-2$. The reflection $s_\beta$ exchanges $E_1,E_2$,
acting on the seed torus by exchanging $X_1,X_2$.
If the $2$ points on component $1$ coincide, this label exchange is the identity on symplectic leaves satisfying $X_1=X_2$,
and $E_1-E_2$ becomes the class of an interior $(-2)$-curve. On opposite sections ($v_i=v$, $v_j=-v$), the condition that the centers lie on the same fiber is $X_iX_j=1$.
Mutating at $i$ gives $X'_i=X'_j$. Pulling back the root of the label exchange after mutation gives, by \eqref{eq:mutE},
the strict transform $F_v-E_i-E_j$ of that fiber.
\end{example}

\appendix
\section{Geometric proof via the Torelli theorem and Sarkisov factorization}\label{app:geom}
In this appendix we give a geometric alternative proof of Theorem~\ref{main:alg} for arbitrary toric presentations of Section~\ref{sec:setup}. First we realize the input isometry as an isomorphism of surface pairs.
\begin{proposition}[A Torelli-type theorem; cf.\ {\cite[Thm.~1.8, Rem.~1.9]{ghkmod}}]\label{prop:torelli}
For any two toric presentations $S,T$ and $(g,\eta,h)\in\widehat{\Adm}(S,T)$,
there exist respective centers $c_S,c_T$ and an isomorphism of surface pairs
$f:(Y_{S,c_S},D_{S,c_S})\to(Y_{T,c_T},D_{T,c_T})$
whose action $f^*$ on the Picard lattice agrees with $g$ and whose boundary correspondence is $(\eta,h)$.
\end{proposition}
\begin{proof}
Writing $v_S$ for the homomorphism $v:\Z^I\to N$ of the toric presentation $S$, we have that $Q_S=\langle D^S_j\rangle^\perp\simeq\ker(v_S)$ is a direct summand of $\Z^I$ (the quotient is $\im(v_S)$ and is free).
Hence by \eqref{eq:period} we can realize any character $Q_S\to\C^\times$ as a period map. The same holds for $T$,
so the space of pairs of centers $(c_S,c_T)$ satisfying $\varphi_{T,c_T}(\lambda)=\varphi_{S,c_S}(g\lambda)^\eta$ is isomorphic to a torus and surjects onto both parameter spaces $(\C^\times)^I$.
Over the complex numbers we can choose a pair of centers $(c_S,c_T)$ avoiding the Zariski closed conditions that centers with distinct labels coincide on either side or that $\varphi_{S,c_S}(\alpha)=1$ for any $\alpha\in Q_S$ ($\alpha^2=-2$)
(countably many proper closed subsets). Neither surface then has an interior $(-2)$-curve.

In this case the nef cone is determined within the component $\mathcal{P}_S$ of the positive cone by nonnegative intersection with boundary component classes and effective numerical exceptional classes
\cite[Lemma~2.15]{ghkmod}, \cite[Lemma~2.3]{friedman}. The latter are precisely the positive numerical exceptional classes by \eqref{eq:exc-crit} in Lemma~\ref{lem:positive},
so admissibility implies that $g$ matches the nef cones (and hence the ample cones). Renumber the target boundary, and reverse its orientation and invert its period if $\eta=-1$,
then apply the Torelli theorem \cite[Thm.~1.8, Rem.~1.9]{ghkmod}.
\end{proof}

Pulling back the projection to the target toric surface along $f$ and blowing up the nodes needed for the two toric presentations gives
projections $\overline{Y}_0\leftarrow Z\to\overline{Y}_1$ from a common surface $Z$ to the two toric surfaces.
Lutz's Sarkisov factorization \cite[Appendix, Thm.~A.4]{lutz} (with Case C of Proposition A.11 supplemented by the arguments of Proposition~\ref{prop:exit} and Remark~\ref{rem:lutz}) connects the two projections by corner blowups and their inverses,
elementary transformations of ruled surfaces, and toric isomorphisms. For generation of the group of birational transformations of the projective plane preserving the logarithmic $2$-form, see also \cite[Thm.~1]{blanc}.

Labeling each elementary transformation centered at an interior point by its center's label gives the lattice action of mutation by Lemma~\ref{lem:wordmodel} (an elementary transformation centered at a corner can be expressed using star subdivisions and their inverses).
At the end, match the labels of the exceptional curves and the basis of $N$, and choose the starting point and the boundary orientation determined by $f$.
The remaining translation matches the labeled centers and acts as the identity on the lattice and the boundary orientation.
Thus the resulting sequence $w$ satisfies $w^*=(g,\eta,h)$.

\begin{remark}[The converse deduction from combinatorial factorization]\label{rem:converse-torelli}
Although in this appendix we deduced Theorem~\ref{main:alg} from the Torelli theorem (Proposition~\ref{prop:torelli}),
conversely the combinatorial factorization of Section~\ref{sec:algorithm} (Theorem~\ref{main:alg}) and Lemma~\ref{lem:wordmodel}
give the existence of the isomorphism of surface pairs in Proposition~\ref{prop:torelli} directly
(for a sequence $w:S\to T$ with $w^*=(g,\eta,h)$, set $c_S\in U_w$, $c_T=c_w$, and $f=f_w$).
Moreover, for an admissible isometry between two surface pairs $(Y_x,D_x),(Y_y,D_y)$ of fixed periods that preserves the nef cones and periods,
specializing the operation sequence obtained from Theorem~\ref{main:alg} to elementary transformations as in the proof of Theorem~\ref{thm:special}
directly constructs an isomorphism of surface pairs inducing the desired lattice action without invoking the Torelli theorem.
\end{remark}

\printbibliography[title={References}]

\par\bigskip
\begingroup\small
\noindent\textsc{Yuma Mizuno, School of Mathematical Sciences, University College Cork,}\\\textsc{Western Road, Cork, Ireland.}\par
\noindent Email \href{mailto:YMizuno@ucc.ie}{\texttt{YMizuno@ucc.ie}}
\par\endgroup

\end{document}